\documentclass[12pt]{amsart}
\usepackage{amssymb, verbatim}
\usepackage{amsthm}
\usepackage{epsfig,color}
\usepackage{enumerate}
\usepackage{color,url}
\usepackage{graphicx}
\usepackage{subcaption}
\usepackage{float}
\usepackage{placeins}
\usepackage{tikz}
\usepackage{xcolor}
\usepackage{cite}
\usepackage{amsmath}
\usetikzlibrary{arrows.meta}

\date{\today}

\newtheorem{theorem}{Theorem}[section]

\newtheorem{lemma}[theorem]{Lemma}
\newtheorem{proposition}[theorem]{Proposition}
\theoremstyle{definition}

\theoremstyle{remark}
\newtheorem{remark}{Remark}

\makeatletter
\@namedef{subjclassname@2020}{%
 \textup{2020} Mathematics Subject Classification}
\makeatother

\numberwithin{equation}{section}

\usepackage[T1]{fontenc}

\newcommand{\hyper}[5]{\,{}_{#1}F_{#2}\left(\!\!%
\begin{array}{cc}{\displaystyle{#3}}\\[-0.1ex]
{\displaystyle{#4}} \end{array}\Big| \,{\displaystyle{#5}}
\right)}

\begin{document}
\title{Finite orthogonal polynomial systems on the paraboloid}
\author{Hasan \"{O}zkan \c{C}etin}
\address{Ankara University, Graduate School of Natural and Applied Sciences, Department of Mathematics, 06110, D\i\c{s}kap\i, Ankara, T\"{u}rkiye; National Defence University, Turkish Military Academy, 06420, \c{C}%
ankaya, Ankara, T\"{u}rkiye}
\email{hocetin@ankara.edu.tr, hasanozkan.cetin@msu.edu.tr}
\author{Rabia Akta\c{s} Karaman}
\address{Ankara University, Faculty of Science, Department of Mathematics,
06100, Tando\u{g}an, Ankara, T\"{u}rkiye }
\email{ raktas@science.ankara.edu.tr}
\thanks{}
\date{\today }

\begin{abstract}
The primary objective of this work is to define finite orthogonal
polynomials on the paraboloid and its boundary. We
introduce two classes of finite orthogonal polynomials on the solid
paraboloid, deducing their corresponding differential equations alongside
their recurrence formulas. Moreover, we show that under a suitable limit scaling,
one of these families is transformed into the Laguerre polynomials on the paraboloid.
Likewise, two families of finite orthogonal polynomials are constructed on the
surface of the paraboloid, and their specific characteristics are investigated.
\end{abstract}

\maketitle

\section{Introduction}

The Jacobi, Laguerre, and Hermite polynomials are well-known examples of classical orthogonal polynomial families. They constitute infinite sequences of orthogonal polynomials and are characterized by second-order differential equations with polynomial coefficients (see \cite{Boch}). In addition to these classical families, finitely orthogonal polynomial systems arise as particular solutions of such equations.  The hypergeometric polynomial families $M_m^{(p,q)}$, $N_m^{(p)}$, and $I_m^{(p)}$ are associated with the F, inverse Gamma, and Student's $t$ distributions, respectively, with respect to which they form orthogonal systems. Their use in function approximation and numerical integration has been investigated in \cite{M1}. These families are closely related to classical orthogonal polynomials, with $M_m^{(p,q)}$ connected to Jacobi polynomials and $N_m^{(p)}$ to generalized Bessel and Laguerre polynomials. Although less extensively studied than their infinite counterparts, finitely orthogonal polynomial systems have attracted increasing interest in recent years (see \cite{GA, GAM1, GAM2,GL, GLA, GCO, M2, MSA, SMA}).

The theory of orthogonal polynomials in several variables has applications across a broad range of mathematical disciplines, including approximation methods, harmonic analysis, and the investigation of eigenvalue problems for partial differential operators. Their study becomes particularly challenging when the underlying domains are non-product regions and the associated measures do not arise from simple tensor-product constructions. Nevertheless, for several classical domains such as spherical surfaces, solid balls, and simplex, a comprehensive theory has been developed. This theory encompasses explicit orthogonal bases, Fourier expansions, differential equations with polynomial coefficients, cubature formulas, reproducing kernels, and approximation properties (see \cite{DaiX, DX, PX, PX2, X1, X2}).

More recently, considerable attention has been devoted to orthogonal polynomial structures associated with quadratic surfaces of revolution. These investigations are closely connected with the theory of spherical harmonics and the classical theory of orthogonal polynomials in the unit ball. Further developments include Fourier orthogonal expansions on conic surfaces and their interiors, orthogonal polynomials on the cone, double cone, hyperboloid, and paraboloid \cite{CA, X3, X4, X5, X6}, and polynomial systems on domains of revolution and symmetric planar domains, together with their approximation properties \cite{X7, X8, X9}. In \cite{X6, X10}, orthogonal polynomial systems including Jacobi and Laguerre polynomials on both the solid paraboloid
\[
\mathbb{U}^{d+1}
=
\left\{
(x,t):\|x\|\leq \sqrt{t},\;
x\in\mathbb{R}^{d},\;
0\leq t\leq \tau
\right\}
\]
and its boundary surface
\[
\mathbb{U}_{0}^{d+1}
=
\left\{
(x,t):\|x\|=\sqrt{t},\;
x\in\mathbb{R}^{d},\;
0\leq t\leq \tau
\right\},
\]
where $\tau$ is a nonnegative real number, have been investigated with respect to weights involving the factor $(t-\|x\|^2)^{\nu-\frac12}$, where $\nu>-\frac12$ and the remaining factor is determined by the corresponding univariate Jacobi or Laguerre weight. Both families were shown to satisfy second-order differential equations whose eigenvalues depend on both the polynomial degree and an additional index associated with the choice of basis. Related orthogonal systems were also introduced on the surface of the paraboloid and several of their properties were established in \cite{X6, X10}.

In recent years, finitely orthogonal polynomial systems on the cone and its boundary have been introduced \cite{ECA}. In particular, their recurrence relations, differential equations, and connections with classical orthogonal polynomials have been investigated. These developments provide a natural motivation for further studying finite orthogonality in related conic domains. Motivated by these developments, the present paper focuses on multivariate finitely orthogonal polynomial systems defined on the unbounded solid paraboloid
\[
\mathbb{U}^{d+1}
=
\left\{
(x,t):\|x\|\leq\sqrt{t},\;
x\in\mathbb{R}^{d},\;
0\leq t<\infty
\right\}
\]
and its boundary
\[
\mathbb{U}_{0}^{d+1}
=
\left\{
(x,t):\|x\|=\sqrt{t},\;
x\in\mathbb{R}^{d},\;
0\leq t<\infty
\right\},
\]
for $d\geq2$.
On the solid paraboloid, finite orthogonality is considered with respect to weights of the form
\[
\mathcal{W}_{\nu}(x,t)
=
\varrho(t)(t-\|x\|^2)^{\nu-\frac12},
\qquad \nu>-\frac12,
\]
where $\varrho$ is a suitable weight function on $\mathbb{R}_{+}=[0,\infty)$ associated with univariate finite orthogonal polynomials. On the conic surface, we consider corresponding finite orthogonality structures with respect to measures of the form $\varrho(t)\,d\sigma(x,t)$, where $d\sigma$ represents the corresponding measure on the surface. Our approach brings together finite univariate orthogonal polynomial systems, spherical harmonics, and classical multivariate orthogonal polynomial families defined on the unit ball.

The main objective of this work is to establish four new classes of finitely orthogonal polynomials on the solid paraboloid and its surface and  to investigate their fundamental properties. By employing univariate finite orthogonal polynomial systems of the first and second classes, we construct new multivariate systems associated with the weight functions
\[
\mathcal{W}_{p,q,\nu}(x,t)
=
(t-\|x\|^2)^{\nu-\frac12}
\frac{t^q}{(1+t)^{p+q}}
\]
and
\[
\mathcal{W}_{p,\nu}(x,t)
=
(t-\|x\|^2)^{\nu-\frac12}
t^{-p}e^{-1/t}
\]
on the solid paraboloid, together with their analogues on the conic surface. Although the construction follows the usual approach for orthogonal polynomials on conic domains, it extends the theory to finite orthogonal structures associated with these new weights. In addition to constructing explicit orthogonal bases, we derive differential and differential-difference equations satisfied by the resulting polynomial families. Their recurrence relations are also established, and suitable limit transitions are obtained to show that the first families of finitely orthogonal polynomials on the solid paraboloid and its surface converge to the corresponding Laguerre polynomial systems. These results provide a unified approach for the construction of finite orthogonal polynomial systems on conic domains and for the investigation of their differential equations, recurrence relations, and connections with classical Laguerre polynomials.

The organization of the paper is described below: Section 2 provides the necessary background, discussing finite orthogonal polynomial families in the univariate setting, along with multivariate orthogonal polynomial systems defined on the ball and the paraboloid. Section 3 introduces two classes of finite orthogonal polynomials on the solid paraboloid, taking inspiration from the first class 
$M_{m}^{(p,q)}\left( x\right) $ and second class $N_{m}^{(p)}\left( x\right) 
$ of univariate finite polynomials. We demonstrate that the first family
arises as a solution of a second-order differential equation, while the second is characterized as a solution to a second-order difference-differential equation. In addition, recurrence relations are derived for both families, and it is established
that the first finite class is transformed into Laguerre polynomials on the
paraboloid in the appropriate scaling limit. Finally, the last section constructs two
finite orthogonal families on the paraboloid surface, detailing their differential equations, and limiting
behaviors; notably, the first surface family yields the Laguerre polynomials
associated with the surface of the paraboloid under limit conditions.

\section{Preliminary Results}

\setcounter{equation}{0}

In this section, for the purpose of examining finite orthogonal structures on the solid
paraboloid and its boundary surface, we recall some properties of univariate finite orthogonal polynomials,  spherical harmonics, multivariate orthogonal polynomials defined on the unit ball and the paraboloid. The relevant background material is presented in the following subsections.
\subsection{Univariate finite orthogonal polynomials}

Let $\varrho(x)$ be a nonnegative integrable function on $[a,b]$. We consider a polynomial $\phi_m$ of exact degree $m$, belonging to the orthogonal polynomial system associated with the weight $\varrho$.  The inner product
is given by%
\begin{equation*}
\left\langle \phi _{m},\phi _{n}\right\rangle
_{\varrho}=a_{\varrho}\int\limits_{a}^{b}\phi _{n}\left( x\right) \phi _{m}\left(
x\right) \varrho\left( x\right) \mathrm{d}x=h_{m}\delta _{m,n},~m,n=0,1,\ldots .
\end{equation*}%
In this expression, $\delta _{m,n}$ represents Kronecker delta, $h_{m}$ is the squared norm of $\phi _{m}$, and $a_{\varrho}$ is is selected as the normalization factor so that $\left\langle 1,1\right\rangle _{\varrho}=1.$ The classical orthogonal polynomials are characterized as solutions of second-order linear differential equations of the following type \cite{Boch} 
\begin{equation*}
\left( ax^{2}+bx+c\right) y_{m}^{\prime \prime }+\left( dx+e\right)
y_{m}^{\prime }-m\left( \left( m-1\right) a+d\right) y_{m}=0
\end{equation*}%
where $a,b,c,d,$ and $e$ are real parameters. As shown in \cite{M1}, this equation admits six families of orthogonal polynomial solutions. Three correspond to the classical infinitely orthogonal Jacobi, Laguerre, and Hermite polynomials  \cite{Boch}, while the other three, denoted by $M_m^{(p,q)}(x)$, $N_m^{(p)}(x)$, and $I_m^{(p)}(x)$, form finitely orthogonal systems with respect to the F-sampling, inverse Gamma, and T-sampling distributions, respectively \cite{M1}. Unlike infinite orthogonality, finite orthogonality holds only for a finite number of polynomials under suitable parameter restrictions. Here, we focus on the two families $M_m^{(p,q)}(x)$ and $N_m^{(p)}(x)$, studied by Masjed-Jamei \cite{M1}.
\subsubsection{First Class of Finite OPs:}

For the first class of finite orthogonal polynomials $M_{m}^{\left(
p,q\right) }\left( x\right) $, the weight function is defined as 
\begin{equation*}
\varrho_{p,q}(x)=\frac{x^{q}}{\left( 1+x\right) ^{p+q}},~0\leq x<\infty .
\end{equation*}%
The normalization constant $a_{p,q}$, determined via $a_{p,q}\int%
\limits_{0}^{\infty }\varrho_{p,q}(x)\mathrm{d}x=1,$ is given by 
\begin{equation}
a_{p,q}=\frac{\Gamma \left( p+q\right) }{\Gamma \left( p-1\right) \Gamma
\left( q+1\right) };~~p>1,q>-1.  \label{Def:normcons M}
\end{equation}
Here, $\Gamma \left( p\right) $ stands for the Gamma function, defined by 
$$
\Gamma \left( p\right) =\int\limits_{0}^{\infty }x^{p-1}e^{-x}\mathrm{%
d}x,\ {}Re\left( p\right) >0.
$$
The finite polynomials $M_{m}^{\left( p,q\right) }\left( x\right) $ defined by the Rodrigues formula 
\begin{equation}
M_{m}^{\left( p,q\right) }\left( x\right) =\left( -1\right) ^{m}\frac{\left(
1+x\right) ^{p+q}}{x^{q}}\frac{d^{m}\left( x^{n+q}\left( 1+x\right)
^{m-p-q}\right) }{dx^{m}},~m=0,1,2,...  \label{M-Rod}
\end{equation}%
are solutions of the second-order linear differential equation 
\begin{equation}
x\left( 1+x\right) y_{m}^{\prime \prime }\left( x\right) +\left( \left(
2-p\right) x+\left( 1+q\right) \right) y_{m}^{\prime }\left( x\right)
-m\left( m+1-p\right) y_{m}\left( x\right) =0.  \label{equ-M}
\end{equation}
Their orthogonality with respect to $\varrho_{p,q}$ is expressed as
\begin{equation*}
a_{p,q}\int\limits_{0}^{\infty }\frac{x^{q}}{\left( 1+x\right) ^{p+q}}%
M_{m}^{\left( p,q\right) }\left( x\right) M_{n}^{\left( p,q\right) }\left(
x\right) \mathrm{d}x=h_{m}^{\left( p,q\right) }\delta _{m,n},
\end{equation*}%
if and only if $p>2I+1$ and$~q>-1,~$where $I=\max \{m,n\}.$ Here,  the squared
norm $h_{m}^{\left( p,q\right) }$ is defined by
\begin{equation}
h_{m}^{\left( p,q\right) }=\frac{m!\left(  p-m-1\right)  !\left(  p+q-1\right)  !\left(  q+1\right)
_{m}}{\left(  p-2\right)  !\left(  p-2m-1\right)  \left(  p+q-m-1\right)  !}.
\label{Def:norm M}
\end{equation}
A limiting connection exists between $M_{m}^{\left( p,q\right)
}\left( x\right) $ and Laguerre polynomials $L_{m}^{\left( q\right)
}\left( x\right) $. Rescaling the variable yields
\begin{equation}
M_{m}^{\left( p,q\right) }\left( \frac{x}{p}\right) =\left( -1\right) ^{m}%
\frac{\left( 1+x/p\right) ^{p+q}}{x^{q}}\frac{d^{m}\left( x^{m+q}\left(
1+x/p\right) ^{m-p-q}\right) }{dx^{m}},  \label{limit}
\end{equation}%
from which, in the limit as $p\rightarrow \infty$, we obtain the result in \cite{M1} 
\begin{equation}
\underset{p\rightarrow \infty }{\lim }M_{m}^{\left( p,q\right) }\left( \frac{%
x}{p}\right) =\left( -1\right) ^{m}m!L_{m}^{\left( q\right) }\left( x\right) \label{limit}
\end{equation}
where $L_{m}^{\alpha }$ denotes Laguerre polynomial defined via
the Rodrigues formula
\begin{equation*}
L_{m}^{\alpha }(x)=\frac{x^{-\alpha }e^{x}}{m!}\frac{d^{m}}{dx^{m}}%
\left( x^{m+\alpha }e^{-x}\right) ,
\end{equation*}%
satisfying the orthogonality relation, for $\alpha>-1$ (see \cite{R})
\begin{equation*}
\frac{1}{\Gamma ({\alpha }+1)}\int_{0}^{\infty }L_{m}^{\alpha
}(x)L_{n}^{\alpha }(x)x^{\alpha }e^{-x}\mathrm{d}x=\frac{({\alpha }+1)_{m}}{%
m!}\delta _{m,n}.
\end{equation*}
Furthermore, the finite polynomials $M_{m}^{\left( p,q\right) }\left( x\right) $ verify the following recurrence relations
\begin{eqnarray}
M_{m+1}^{\left( p,q\right) }\left( x\right)  &=&\left( \frac{\left( p-\left(
2m+1\right) \right) \left( p-\left( 2m+2\right) \right) }{\left( p-\left(
m+1\right) \right) }x\right.   \label{recurrenceM} \\
&&+\left. \frac{\left( p-\left( 2m+1\right) \right) \left( 2m\left(
m+1\right) -p\left( q+2m+1\right) \right) }{\left( p-\left( m+1\right)
\right) \left( p-2m\right) }\right) M_{m}^{\left( p,q\right) }\left(
x\right)   \notag \\
&&-\left( \frac{m\left( p-\left( 2m+2\right) \right) \left( p+q-m\right)
\left( q+m\right) }{\left( p-\left( m+1\right) \right) \left( p-2m\right) }%
\right) M_{m-1}^{\left( p,q\right) }\left( x\right),   \notag
\end{eqnarray}%
and
\begin{eqnarray}
M_{m+1}^{\left( p,q\right) }\left( x\right)&=&\left( (p-2)x-(q+1)\right) M_{m}^{\left( p-2,q+1\right) }\left(
x\right)    \label{recurrenceM2}  \\
&&-m\left( p-(m+3)\right) x(x+1)M_{m-1}^{\left( p-4,q+2\right) }\left(
x\right).   \notag
\end{eqnarray}

\subsubsection{Second Class of Finite OPs:}

For the second class of finite orthogonal polynomials $N_{m}^{(p)}(x)$, the
weight function is defined as 
\begin{equation*}
\varrho_{p}(x)=x^{-p}e^{-\frac{1}{x}},~0\leq x<\infty .
\end{equation*}%
The associated normalization constant $a_{p},$ determined by $%
a_{p}\int\limits_{0}^{\infty }\varrho_{p}(x)\mathrm{d}x=1,$ is given by 
\begin{equation}
a_{p}=\frac{1}{\Gamma \left( p-1\right) },~p>1.  \label{Def:normcons N}
\end{equation}%
The polynomials $N_{m}^{(p)}(x)$ defined via the Rodrigues formula%
\begin{equation*}
N_{m}^{(p)}(x)=(-1)^{m}x^{p}e^{\frac{1}{x}}\frac{d^{m}\left( x^{-p+2m}e^{-%
\frac{1}{x}}\right) }{dx^{m}},~m=0,1,2,...
\end{equation*}%
form a finite orthogonal sequence with respect to the weight function $\varrho_{p}$ over $\left[
0,\infty \right) $ if and only if $p>2I+1,$ where $I=\max \{m,n\}.$ Indeed,
\begin{equation*}
a_{p}\int\limits_{0}^{\infty }x^{-p}e^{-\frac{1}{x}%
}N_{m}^{(p)}(x)N_{n}^{(p)}(x)\mathrm{d}x=h_{m}^{\left( p\right) }\delta
_{m,n},
\end{equation*}%
holds for $p>2I+1,$ where $I=\max \{m,n\}$ with the squared norm
\begin{equation}
h_{m}^{\left( p\right) }=\frac{m!\left( p-m-1\right) !}{\left( p-2m-1\right)
\Gamma \left( p-1\right) }.  \label{normN}
\end{equation}%
The polynomials $N_{m}^{\left( p\right) }\left( x\right) $ satisfy the
second-order linear differential equation%
\begin{equation}
x^{2}y_{m}^{\prime \prime }\left( x\right) +\left( \left( 2-p\right)
x+1\right) y_{m}^{\prime }\left( x\right) -m\left( m+1-p\right) y_{m}\left(
x\right) =0  \label{Dif-N}
\end{equation}%
as well as the recurrence relations \cite{M1} 
\begin{eqnarray}
&&N_{m+1}^{\left( p\right) }\left( x\right)   \label{Nrecrel} \\
&=&\left( \frac{\left( p-\left( 2m+2\right) \right) \left( p-\left(
2m+1\right) \right) }{p-\left( m+1\right) }x-\frac{p\left( p-\left(
2m+1\right) \right) }{\left( p-\left( m+1\right) \right) \left( p-2m\right) }%
\right) N_{m}^{\left( p\right) }\left( x\right)   \notag \\
&&-\frac{m\left( p-\left( 2m+2\right) \right) }{\left( p-\left( m+1\right)
\right) \left( p-2m\right) }N_{m-1}^{\left( p\right) }\left( x\right),  
\notag
\end{eqnarray}%
\begin{eqnarray}
N_{m+1}^{\left( p+2\right) }\left( x\right) =\left( px-1\right) N_{m}^{\left( p\right) }\left( x\right)
-m(p-(m+1))x^{2}N_{m-1}^{\left( p-2\right) }\left( x\right)  \label{Nrecrel2} 
\end{eqnarray}%
and 
\begin{equation}
\frac{d}{dx}N_{m}^{\left( p\right) }\left( x\right) =m\left( p-\left(
m+1\right) \right) N_{m-1}^{\left( p-2\right) }\left( x\right) .
\label{Nderrel}
\end{equation}

\subsection{OPs on the solid paraboloid and on the surface of the paraboloid}
We collect here the main facts about orthogonal polynomial systems associated with the solid paraboloid and its boundary, following \cite{X6}. We also recall the necessary results concerning spherical harmonics and polynomial systems defined on the unit ball.

\subsubsection{OPs on the unit ball}
Consider the $d$-dimensional unit ball 
$$
{\mathbb{B}}^{d}=\{x\in {\mathbb{R}}^{d}:\Vert
x\Vert \leq 1\}
$$
with the weight function ${\mathsf{w}}_{\nu }(x)=(1-\Vert x\Vert ^{2})^{\nu -\frac{1}{2}},\quad \nu >-\frac{1}{2}.$ For functions defined on $\mathbb{B}^{d}$, we use the following normalized inner product
\begin{equation*}
\left\langle f,g\right\rangle _{\nu }=b_{\nu }^{\mathbb{B}}\int_{\mathbb{B}%
^{d}}f\left( x\right) g\left( x\right) {\mathsf{w}}_{\nu }(x)\mathrm{d}x,
\end{equation*}%
with the normalization constant $b_{\nu }^{\mathbb{B}}$ chosen to ensure that $\left\langle 1,1\right\rangle _{\nu }=1.$ Explicitly,
\begin{equation}\label{cons-ball}
b_{\nu }^{\mathbb{B}}=\frac{1}{\int_{{\mathbb{B}}^{d}}{\mathsf{w}}_{\nu }(x)%
\mathrm{d}x}=\frac{\Gamma (\nu +\frac{d+1}{2})}{\pi ^{\frac{d}{2}}\Gamma
(\nu +\frac{1}{2})}.
\end{equation}
We write ${\mathcal{U}}_{m}^{d}({\mathsf{w}}_{\nu})$ for the collection of polynomials of degree exactly $m$ that are orthogonal with respect to this weight function. The dimension of this polynomial space is
\begin{equation*}
\dim {\mathcal{U}}_{m}^{d}=\binom{m+d-1}{m}.
\end{equation*}%
As discussed in  \cite[Chapter 5]{DX}, various explicit orthogonal bases of ${\mathcal{U}}_{m}^{d}({\mathsf{w}}%
_{\nu })$ can be constructed using univariate classical orthogonal
polynomials. A basis of this space can be indexed as $\left\{ P_{\mathbf{k}%
}^{m}:\left\vert \mathbf{k}\right\vert =m,~\mathbf{k\in }\mathbb{N}%
_{0}^{d}\right\} $. Any polynomial $P\in {\mathcal{U}}_{m}^{d}({\mathsf{w}}%
_{\nu })$ satisfies the second-order linear differential equation 
\begin{equation}
\left( \Delta -\left\langle x,\bigtriangledown \right\rangle ^{2}-\left(
2\nu +d-1\right) \left\langle x,\bigtriangledown \right\rangle \right)
P=-m\left( m+2\nu +d-1\right) P,  \label{diffop}
\end{equation}%
where $\Delta$ and $\bigtriangledown $ denote the Laplace and the gradient operators, respectively.

An explicit orthonormal basis for ${\mathcal{U}}_{m}^{d}({\mathsf{w}}_{\nu })$ is obtained by means of Gegenbauer polynomials
\begin{equation}
P_{\mathbf{k}}^{\nu}\left( x\right)  =(h_{\mathbf{k}}^{(\nu)})^{-1/2}\prod \limits_{j=1}%
^{d}\left(  1-\left \Vert {x}_{j-1}\right \Vert ^{2}\right)
^{\frac{k_{j}}{2}}C_{k_{j}}^{\left(  \mu_{j}\right)  }\left(  \frac{x_{j}%
}{\sqrt{1-\left \Vert {x}_{j-1}\right \Vert ^{2}}}\right) \label{P}%
\end{equation}
where the norm square
 \begin{equation}
h_{\mathbf{k}}^{(\nu)}=\frac{\pi^{d/2}\Gamma \left(  \nu+\frac{1}{2}\right)
\left(  \nu+\frac{d}{2}\right)  _{\left \vert \mathbf{k}\right \vert }}%
{\Gamma \left(  \nu+\frac{d+1}{2}+\left \vert \mathbf{k}\right \vert \right)
}\prod \limits_{j=1}^{d}\frac{\left(  \nu+\frac{d-j}{2}\right)  _{\left \vert
\mathbf{k}^{j}\right \vert }\left(  2\nu+2\left \vert \mathbf{k}^{j+1}%
\right \vert +d-j\right)  _{k_{j}}}{k_{j}!\left(  \nu+\frac{d-j+1}{2}\right)
_{\left \vert \mathbf{k}^{j}\right \vert }}\label{Norm},
\end{equation}
$\mu_{j}=\nu+\left \vert \mathbf{k}^{j+1}\right \vert +\frac{d-j}{2},$
and
\begin{equation}\label{notation}
\begin{cases}
{x}_{0}   =0,\  \ {x}_{j}=\left(  x_{1},\dots,x_{j}\right)  , \\
\mathbf{k}   =\left(  k_{1},\dots,k_{d}\right)  ,\  \text{\ }\left \vert
\mathbf{k}\right \vert =k_{1}+\cdots+k_{d}=m,\\
\mathbf{k}^{j}   =\left(  k_{j},\dots,k_{d}\right)  ,\text{ \ }\left \vert
\mathbf{k}^{j}\right \vert =k_{j}+\cdots+k_{d},\  \text{\  \ }1\leq j\leq d,
\end{cases}
\end{equation}
and $\mathbf{k}^{d+1}:=0.$ For $d=1$, orthonormal Gegenbauer polynomials over the interval $[-1,1]$ are $\widetilde{C}_m^{(\nu)}(x)=(h_m^{\nu})^{-1/2}C_m^{(\nu)}(x)$ where $h_m^{\nu}=\frac{\nu (2\nu)_m}{(m+\nu)m!}$ with $\nu\neq 0$, denotes the normalization constant such that $\left\langle 1,1\right \rangle _{\nu }=1$ and $b_\nu =\frac{ \Gamma(\nu+1)}{\sqrt{\pi} \Gamma(\nu+\frac{1}{2})}$ coincides with $b_\nu^{\mathbb{B}}$ for $d =1$.  We also recall a hypergeometric representation of the Gegenbauer polynomials. In terms of the Gauss hypergeometric function, one has \cite[p. 277, Eq. (4)]{R}
\begin{equation}\label{hyper}
C_{m}^{\left(  \nu \right)  }\left(  x\right)  =\frac{\left(
2\nu\right)  _{m}}{m!} \,  \hyper{2}{1}{-m,m+2\nu}{\nu+\frac{1}{2}}{\frac{1-x}{2}},
\end{equation}
where the Gauss hypergeometric function $_{2}F_{1}$ is defined by
\begin{equation}
\hyper{2}{1}{\alpha,\beta}{\gamma}{x}=
{\displaystyle \sum \limits_{k=0}^{\infty}}
\frac{\left(  \alpha\right)  _{k}\left(  \beta\right)  _{k}}{\left(  \gamma\right)  _{k}}\frac{x^{k}}{k!}\label{genhyper}.
\end{equation}
Here, $\left(\alpha \right)_{k}$ denotes the Pochhammer symbol, defined by  $\left(\alpha \right)_{k}=\alpha (\alpha+1)...(\alpha+k-1)$ for $k\geq1$, and $\left(\alpha \right)_{0}=1$, with $\alpha$ allowed to be real or complex.
Further details on orthogonal polynomial bases on the unit ball
can be found in \cite{DX}.

\subsubsection{Spherical Harmonics}

Let $\Delta$ denote the Laplace operator acting on functions in $\mathbb{R}^{d}$, namely,
$$
\Delta =\sum {}_{i=1}^{d}{\partial^{2}_{x_{i}}}, \qquad \partial_{x_{i}}= \frac{\partial}{\partial{x_{i}}}.
$$
We use $\mathcal{P}_{m}^{d}$ to represent the vector space of all homogeneous polynomials of total degree $m$ in $d$ variables. The subspace consisting of harmonic homogeneous polynomials is referred to as the space of spherical harmonics and is defined by
\begin{equation*}
\mathcal{H}_{m}^{d}=\left\{ Y\in \mathcal{P}_{m}^{d}:\Delta Y=0\right\}.
\end{equation*}
The dimensions of $\mathcal{P}_{m}^{d}$ and $\mathcal{H}_{m}^{d}$ are given
respectively by $\dim \mathcal{P}_{m}^{d}=\binom{m+d-1}{m}$ and 
\begin{equation*}
\dim \mathcal{H}_{m}^{d}=\dim \mathcal{P}_{m}^{d}-\dim \mathcal{P}_{m-2}^{d}=%
\binom{m+d-1}{m}-\binom{m+d-3}{m-2}.
\end{equation*}%
If $Y\in \mathcal{P}_{m}^{d},$ it can be represented in polar form as 
\begin{equation*}
Y\left( x\right) =\left\Vert x\right\Vert ^{m}Y\left( x^{\prime }\right)
,~x^{\prime }=\frac{x}{\left\Vert x\right\Vert }\in \mathbb{S}^{d-1},
\end{equation*}%
which indicates that $Y$ is completely determined by its restriction to the
unit sphere $\mathbb{S}^{d-1}:=\left\{ x:\text{ }\left\Vert x\right\Vert
=1\right\} .$ Spherical harmonics of different degrees are orthogonal over $%
\mathbb{S}^{d-1}$. For $m\in \mathbb{N}_{0}$, let $\left\{ Y_{l}^{m}:1\leq
l\leq \dim \mathcal{H}_{m}^{d}\right\} $ denote an orthonormal basis of $%
\mathcal{H}_{m}^{d}.$ The orthogonality relation on $\mathbb{S}^{d-1}$ is
expressed as 
\begin{equation*}
\frac{1}{\omega _{d}}\int_{\mathbb{S}^{d-1}}Y_{l}^{m}\left( x\right)
Y_{l^{\prime }}^{n}\left( x\right) \mathrm{d}\sigma \left( x\right) =\delta
_{m,n}\delta _{l,l^{\prime }},
\end{equation*}%
where
\begin{equation*}
\omega _{d}:=\int_{\mathbb{S}^{d-1}}\mathrm{d}\sigma \left( x\right) =\frac{%
2\pi ^{d/2}}{\Gamma \left( d/2\right) }
\end{equation*}
is the surface area of $\mathbb{S}^{d-1}$. Furthermore, spherical harmonics are eigenfunctions of the Laplace-Beltrami operator, satisfying  \cite[1.4.9]{DaiX}
\begin{equation*}
\Delta^{(x)} _{0}Y=-m\left( m+d-2\right) Y,~~Y\in \mathcal{H}_{m}^{d},
\end{equation*}%
where $\Delta^{(x)} _{0}$ represents the Laplace-Beltrami operator associated with $\mathbb{S}^{d-1}$.

\subsubsection{OPs on the solid paraboloid}
Consider the weight function%
\begin{equation*}
\mathcal{W}_{\nu }(x,t)=\varrho(t)(t-\Vert x\Vert ^{2})^{\nu -\frac{1}{2}},\quad \nu >-%
\tfrac{1}{2}
\end{equation*}%
defined on the solid paraboloid ${\mathbb{U}}^{d+1}=\left\{ (x,t):\Vert
x\Vert \leq \sqrt{t},\,\,x\in \mathbb{R}^{d},\,\,0\leq t\leq \tau \right\} ,$
where $\tau$ is nonnegative real number and $\varrho$ is a weight function on the interval ${\mathbb{R}}_+=[0,\infty)$.
For functions defined on ${\mathbb{U}}^{d+1}$, the normalized inner product is defined as
\begin{equation*}
{\langle }f,g{\rangle }_\nu:=\mathfrak{e}_{\nu }\int_{{\mathbb{U}}%
^{d+1}}f(x,t)g(x,t)\mathcal{W}_{\nu }(x,t)\mathrm{d}x\mathrm{d}t,
\end{equation*}%
where $\mathfrak{e}_{\nu }$ is a normalization constant such that ${\langle }1,1{\rangle }_\nu=1$, given by 
\begin{equation}
\mathfrak{e}_{\nu }=b_{\nu }^{{\mathbb{B}}}\times{a_{\nu }}\quad \hbox{with}%
\quad a_{\nu }=\frac{1}{\int_{0}^{\infty }t^{\nu +\frac{d-1}{2}}\varrho(t)\mathrm{d}t}  \label{nor-cone}
\end{equation}%
where $b_{\nu }^{{\mathbb{B}}}$ is given by (\ref{cons-ball}). This normalization is readily verified by applying a separation of variables 
\begin{equation*}
\int_{{\mathbb{U}}^{d+1}}f(x,t)\mathcal{W}_{\nu }(x,t)\mathrm{d}x\mathrm{d}%
t=\int_{0}^{\infty }\int_{{\mathbb{B}}^{d}}f(\sqrt{t}y,t)(1-\Vert y\Vert ^{2})^{\nu
-\frac{1}{2}}\mathrm{d}y\,t^{\nu +\frac{d-1}{2}}\varrho(t)\mathrm{d}t.
\end{equation*}%
We denote $\mathcal{U}_{m}({\mathbb{U}}^{d+1},\mathcal{W}_{\nu })$ for the space of orthogonal polynomials of degree exactly $m$ in $d+1$ variables. A convenient basis for this space is constructed by means of orthogonal polynomials on the unit ball and univariate orthogonal polynomial families.\\

Let ${\mathbb{P}}_{n}=\{P^{n}_{{\mathbf{k}}}:|{\mathbf{k}}|=n\}$ denote an
orthonormal basis of  $\mathcal{U}_{n}({\mathbb{B}}^{d},{\mathsf{w}}
_{\nu })$ for $n\leq m,$ with parity: each polynomial is even in every variable when $n$ is even and odd in every variable when $n$ is odd, and let $q_{m-n}^{{\gamma+n }}$ be a univariate polynomial orthogonal with respect to $t^{{\gamma }}\varrho(t)$ on ${%
\mathbb{R}}_{+}$. Defining 
\begin{equation}
{\mathsf{Q}}_{{\mathbf{k}},m}(x,t)=q_{m-n}^{{n+\gamma }}(t)t^{\frac{n}{2}}P^{n}_{%
{\mathbf{k}}}\!\left( \frac{x}{\sqrt{t}}\right) ,\qquad |{\mathbf{k}}%
|=n,\quad 0\leq n\leq m,  \label{eq:sQcone}
\end{equation}%
with ${\gamma }=\nu +\frac{d-1}{2}$, the set ${\mathbb{Q}}_{m}=\{{\mathsf{Q}}%
_{{\mathbf{k}},m}:|{\mathbf{k}}|=n,\,0\leq n\leq m\}$ forms a basis for $%
\mathcal{U}_{m}({\mathbb{U}}^{d+1},\mathcal{W}_{\nu })$. A key instance of such
polynomials is the family of Laguerre polynomials on the paraboloid, defined
by 
\begin{equation*}
{\mathsf{L}}_{{\mathbf{k}},m}^{\beta ,\nu }(x,t)=L_{m-n}^{n+\nu +{\beta }+%
\frac{d-1}{2}}(t)t^{\frac{n}{2}}P_{{\mathbf{k}}}^{n}\left( \frac{x}{\sqrt{t}}%
\right) ,\quad |{\mathbf{k}}|=n,\,\,0\leq n\leq m
\end{equation*}%
where $L_{n}^{\alpha }$ denotes the classical Laguerre polynomial.
The Laguerre polynomials ${\mathsf{L}}_{{\mathbf{k}},m}^{\beta ,\nu }(x,t)$
are orthogonal on ${\mathbb{U}}^{d+1}$
\begin{equation*}
{\mathbb{U}}^{d+1}=\left\{ (x,t):\Vert x\Vert \leq \sqrt{t},\,\,x\in {%
\mathbb{R}}^{d},\,\,0\leq t<\infty \right\}
\end{equation*}%
with respect to the weight function%
\begin{equation*}
\mathcal{W}^{L}_{{\beta },\nu }(x,t)=(t-\Vert x\Vert ^{2})^{\nu -\frac{1}{2}}t^{\beta
}e^{-t},
\end{equation*}%
where $\nu >-\tfrac{1}{2}$ and ${\beta }>-\frac{d+1}{2}$, 
with respect to the inner product
\begin{equation*}
{\langle }f,g{\rangle }_{\nu }:=\mathfrak{e}_{\nu }^L \int_{{\mathbb{U}}%
^{d+1}}f(x,t)g(x,t)\mathcal{W}^{L}_{{\beta },\nu }(x,t)\mathrm{d}x\mathrm{d}t,
\end{equation*}%
where $\mathfrak{e}_{\nu }^L$ is a normalization constant given by $\mathfrak{e}_{\nu }^L=\frac{b_{\nu }^{{\mathbb{B}}}}{\Gamma(\beta+\nu+\tfrac{d+1}{2})}$. The norm square of the polynomials ${\mathsf{L}}_{{\mathbf{k}},m}^{\beta ,\nu }(x,t)$ is obtained as
\begin{equation}\label{Lagu-norm}
\left\|\mathsf L_{\mathbf{k},m}^{\beta,\nu}\right\|^{2}=
\frac{(\beta+\nu+\frac{d+1}{2})_m}
{(m-n)!}.
\end{equation}
For $\beta =0,$ the Laguerre polynomials on the paraboloid form a family of solutions to a second order partial differential equation
\begin{equation*}
\mathcal{D}_{L}^{\nu }u=-\left( m-\frac{n}{2}\right) u
\end{equation*}%
where the operator $\mathcal{D}_{L}^{\nu }$\textbf{\ }is defined as \cite{X10}
\begin{equation}
\mathcal{D}_{L}^{\nu }=\left[ t\partial _{t}^{2}+\left\langle x,\nabla
_{x}\right\rangle \partial _{t}+\frac{1}{4}\Delta _{x}-\frac{1}{2}%
\left\langle x,\nabla _{x}\right\rangle+(\nu+\tfrac{d+1}{2}-t)\partial _{t} \right] ,~\nu >-\frac{1}{2},
\label{equ-Laguerre}
\end{equation}%
where $\bigtriangledown _{x}$ and $\Delta _{x}$ are gradient and Laplace operators on the variable $x$, respectively.

\subsubsection{OPs on the surface of the paraboloid}

We consider the surface of the paraboloid, described by
\begin{equation*}
\mathbb{U}_{0}^{d+1}:=\left\{ \left( x,t\right) \in \mathbb{U}%
^{d+1}:\left\Vert x\right\Vert =\sqrt{t},\text{ }0\leq t\leq \tau \right\} .
\end{equation*}
A bilinear form on this surface is defined by
\begin{equation*}
\left\langle f,g\right\rangle _{\varrho}:=\mathfrak{e}_{\varrho}\int_{\mathbb{U}_{0}^{d+1}}f\left(
x,t\right) g\left( x,t\right) \varrho\left( t\right) \mathrm{d}\sigma \left(
x,t\right) 
\end{equation*}%
where $\varrho\left( t\right) $ is a nonnegative function on $\left[ 0,\infty
\right) $ satisfying $\int\limits_{0}^{\infty }t^{d-1}\varrho\left( t\right) \mathrm{d}t<\infty $. Here, $\mathrm{d}\sigma $ denotes the surface measure on $\mathbb{U}_{0}^{d+1},$ and $\mathfrak{e}_{\varrho}$ is determined by the normalization condition $\left\langle 1,1\right\rangle_\varrho=1.$ This bilinear form defines an inner
product on the polynomial space $\mathbb{R}\left[ x,t\right]
/\left\langle \left\Vert x\right\Vert ^{2}-t\right\rangle ,$ which consists
of polynomials in $x$ and $t$ modulo the ideal generated by $\left\Vert
x\right\Vert ^{2}-t.$ Let ${\mathcal{U}}_{m}({\mathbb{U}}_{0}^{d+1},\varrho)$
denote the space of orthogonal polynomials with respect to ${\langle }.,.{%
\rangle }_{\varrho}.$ Its dimension is 
\begin{equation*}
\dim {\mathcal{U}}_{m}({\mathbb{U}}_{0}^{d+1},\varrho)=\binom{m+d}{m}+\binom{m+d-2%
}{m-2}.
\end{equation*}%
Choosing $\tau=\infty $ and $\varrho_{\beta }\left( t\right) =t^{\beta }e^{-t}$, consider the inner product
\begin{equation*}
\left\langle f,g\right\rangle _{\beta }:=\mathfrak{e}_{\beta }\int_{\mathbb{U}%
_{0}^{d+1}}f\left( x,t\right) g\left( x,t\right) t^{\beta }e^{-t}\mathrm{d}%
\sigma \left( x,t\right) 
\end{equation*}
where the normalization factor is $\mathfrak{e}_\beta= \frac{1}{\varpi _{d}}\frac{1}{\Gamma \left( \beta+\frac{%
d+1}{2}\right) }$ such that $\left\langle 1,1\right\rangle _{\beta}=1$ and $\varpi _{d}$ is the
surface area of $\mathbb{S}^{d-1}.$

Choose an orthonormal basis $\left\{ Y_{l}^{n}:1\leq l\leq \dim \mathcal{H}_{n}^{d}\right\} $ of $\mathcal{H}_{n}^{d}.$ Using these spherical harmonics, a basis of ${%
\mathcal{U}}_{m}({\mathbb{U}}_{0}^{d+1},\varrho_{\beta })$ can be constructed in terms of Laguerre polynomials as follows
\begin{equation*}
\mathcal{T}_{m,n,l}^{\beta ,L}\left( x,t\right) =L_{m-n}^{n+\beta+\frac{d-1}{2}}\left(
t\right) t^{\frac{n}{2}}Y_{l}^{n}\left( \frac{x}{\sqrt{t}}\right) ,~0\leq
n\leq m,~1\leq l\leq \dim \mathcal{H}_{n}^{d}.
\end{equation*}
The norm square of these polynomials is
\begin{equation}\label{norm-sur}
 \left\|\mathcal{T}_{m,n,l}^{\beta,L}\right\|^{2}=\frac{(\beta+\frac{d+1}{2})_m}{(m-n)!}.
\end{equation}
These polynomials satisfy the second-order differential
equation when $\beta =-\frac{1}{2}$
\begin{equation*}
\left( t\partial _{t}^{2}+\left( \frac{d}{2}-t\right) \partial _{t}+\frac{1}{%
4t}\Delta _{0}^{\left( x\right) }\right) u=-\left( m-\frac{n}{2}\right) u
\end{equation*}%
where $\Delta _{0}^{\left( x\right) }$ represents the Laplace-Beltrami operator on the sphere $\mathbb{S}^{d-1}$, with angular variable $\frac{x}{\sqrt{t}}$, for $d\geq 2$ (see \cite{X10}).

\section{Finite orthogonal polynomials on a solid paraboloid}
In this section, we introduce two classes of finitely orthogonal polynomials on a solid paraboloid, the first expressed in terms of $M_{m}^{(p,q)}$ and the second in terms of $N_{m}^{(p)}$.\\
On the solid paraboloid
\begin{equation*}
{\mathbb{U}}^{d+1}=\left\{ (x,t):\Vert x\Vert \leq \sqrt{t},\,\,x\in {%
\mathbb{B}}^{d},\,\,0\leq t<\infty \right\},
\end{equation*}
we investigate finite orthogonal
polynomial systems associated with the weight function
\begin{equation}
\mathcal{W}_{\nu }(x,t)=\varrho(t)(t-\Vert x\Vert ^{2})^{\nu -\frac{1}{2}},\quad \nu >-%
\tfrac{1}{2}  \label{eq:Wmu-cone}
\end{equation}
with respect to the inner product
\begin{equation*}
{\langle }f,g{\rangle }_{\nu }:=\mathfrak{e}_{\nu }\int_{{\mathbb{U}}%
^{d+1}}f(x,t)g(x,t)W_{\nu }(x,t)\mathrm{d}x\mathrm{d}t
\end{equation*}
where $\varrho$ is a weight function on ${\mathbb{R}}_{+}$ and $\mathfrak{e}_{\nu }$ is a normalization constant defined ${\langle }1,1{\rangle }%
_{\nu }=1,$ given as in (\ref{nor-cone}). Here, we consider two different choices of the function $\varrho(t)$. In the
first case, choosing $\varrho\left( t\right) =\frac{t^{q}}{\left( 1+t\right) ^{p+q}%
}$, we derive the first finite family on the solid paraboloid. In the second
case, choosing $\varrho\left( t\right) =t^{-p}e^{-1/t}$, we obtain the second
finite family on the solid paraboloid. 
\subsection{First finite OPs on the paraboloid}

We consider the weight function 
\begin{equation*}
\mathcal{W}_{p,q,\nu }\left( x,t\right) =(t-\Vert x\Vert ^{2})^{\nu -\frac{1}{2}}\frac{%
t^{q}}{\left( 1+t\right) ^{p+q}}
\end{equation*}%
on the solid paraboloid ${\mathbb{U}}^{d+1},$ along with the corresponding
inner product 
\begin{equation*}
\left\langle f,g\right\rangle _{p,q,\nu }=\mathfrak{e}_{p,q,\nu }^{M}\int_{{\mathbb{U}}%
^{d+1}}f\left( x,t\right) g\left( x,t\right) \mathcal{W}_{p,q,\nu }\left( x,t\right) 
\mathrm{d}x\mathrm{d}t,
\end{equation*}%
where $\mathfrak{e}_{p,q,\nu }^{M}$ is the normalization constant such that $\left\langle 1,1\right\rangle _{p,q,\nu }=1$. The weight function $\mathcal{W}_{p,q,\nu }$ is positive in the interior of the paraboloid. Using the change of variables
$x=\sqrt{t}y$, its integral over the paraboloid can be written as
\[
\begin{aligned}
&\int_{\mathbb{U}^{d+1}}
\mathcal{W}_{p,q,\nu }(x,t)\,dx\,dt\\
&\quad =
\left(
\int_{\mathbb{B}^d}
(1-\|y\|^2)^{\nu-\frac12}\,dy
\right)
\int_0^\infty
\frac{t^{q+\nu+\frac{d-1}{2}}}{(1+t)^{p+q}}\,dt.
\end{aligned}
\]
The integral over the unit ball is finite for
$\nu>-\frac12$, while the radial integral is finite
provided that
\[
q>-\nu-\frac{d+1}{2},\qquad p>\nu+\frac{d+1}{2}.
\]
The normalization constant is defined by $\mathfrak{e}_{p,q,\nu }^{M}=b_{\nu }^{\mathbb{B}}\times a_{p-\nu -\frac{d-1}{2},q+\nu +\frac{d-1}{2}},$ where
\begin{equation*}
b_{\nu }^{\mathbb{B}}=\frac{\Gamma (\nu +\frac{d+1}{2})}{\pi ^{\frac{d}{2}}\Gamma
(\nu +\frac{1}{2})};~~\nu>-1/2
\end{equation*}
 and
\begin{equation*}
a_{p,q}=\frac{\Gamma \left( p+q\right) }{\Gamma \left( p-1\right) \Gamma
\left( q+1\right) };~~p>1,q>-1,
\end{equation*}
defined by (\ref{cons-ball}) and (\ref{Def:normcons M}), respectively.\\
Let ${\mathcal{U}}^{d+1}_{m}(\mathcal{W}_{p,q,\nu }):={\mathcal{U}}_{m}({\mathbb{U}}%
^{d+1},\mathcal{W}_{p,q,\nu })$ be the space of orthogonal polynomials of exactly degree $m$
with respect to the inner product $\left \langle .,.\right \rangle _{p,q,\nu
}. $

\subsubsection{First finite orthogonal structure on the paraboloid}

Throughout the paper, we use the multi-index notation $\mathbf{k}=(k_1,\ldots,k_d)$ and write
$$
|\mathbf{k}|:=k_1+\cdots+k_d
$$
Here, $n:=|\mathbf{k}|$ denotes the angular degree, $m$ denotes the total polynomial degree, and $m-n$ denotes the radial degree. Accordingly, we assume $0\le n\le m$.\\
The first class of finite polynomials on the solid paraboloid can be constructed using univariate finite orthogonal
polynomials $M_{m}^{(p,q)}(x)$ and orthogonal polynomials on the unit ball
as follows. 

\begin{proposition}
\label{Mpoly_def} Let ${\mathbb{P}}_{n}=\{P^{n}_{\mathbf{k}}:|{\mathbf{k}}|=n\}$
be an orthonormal basis for ${\mathcal{U}}_{n}({\mathbb{B}}^{d},{\mathsf{w%
}}_{\nu })$ consisting of polynomials with the following parity property: each polynomial is even in every variable when $n$ is even and odd in every variable when $n$ is odd, and set $\gamma =\nu +\frac{d-1}{2}.$
For $n\leq m$, define%
\begin{equation}
\mathcal{M}_{\mathbf{k},m}^{\left( p,q,\nu \right) }\left( x,t\right) =M_{m-n}^{\left(
p-n-\gamma,q+n+\gamma\right)
}\left( t\right) t^{\frac{n}{2}}P_{\mathbf{k}}^{n}\left( \frac{x}{\sqrt{t}}%
\right) ,\text{\quad }\left\vert \mathbf{k}\right\vert =n,~0\leq n\leq m.
\label{polM on the cone}
\end{equation}%
For fixed parameters $p>0,\nu$, and $d$, define
$$
I_{\max}^{(1)}
=
\max\left\{
m\in\mathbb{N}_0:
\nu+2m+\frac{d+1}{2}<p
\right\}.
$$
Then the set $\left\{ \mathcal{M}_{\mathbf{k},m}^{\left( p,q,\nu \right) }\left(
x,t\right) :\left\vert \mathbf{k}\right\vert =n,~\,0\leq n\leq m\right\} $
constitutes an orthogonal basis of ${\mathcal{U}}_{m}(\mathbb{U}%
^{d+1},\mathcal{W}_{p,q,\nu })$, satisfying the orthogonality relation%
\begin{equation*}
\left\langle \mathcal{M}_{\mathbf{k,}m}^{\left( p,q,\nu \right) },\mathcal{M}_{\mathbf{k}%
^{\prime },m^{\prime }}^{\left( p,q,\nu \right) }\right\rangle _{p,q,\nu
}=\mathcal{H}_{m,n}^{\left( p,q,\nu \right) }\delta
_{m,m^{\prime }}\delta _{n,n^{\prime }}\delta _{\mathbf{k},\mathbf{k}^{\prime }}
\end{equation*}
under the condition $q>-\nu -\frac{d+1}{2}$, for all integers $0 \leq m,m^{\prime }\leq  I_{\max}^{(1)}$ where the squared norm $\mathcal{H}_{m,n}^{\left( p,q,\nu \right) }$
is given by 
\begin{equation*}
\mathcal{H}_{m,n}^{\left( p,q,\nu \right) }=\frac{a_{p-\gamma ,q+\gamma}}{%
a_{p-n-\gamma ,q+n+\gamma }}h_{m-n}^{\left( p-n-\gamma ,q+n+\gamma \right) },
\end{equation*}%
with $a_{p,q}$ and $h_{m}^{(p,q)}$ defined as in (\ref{Def:normcons M}) and (%
\ref{Def:norm M}), respectively.
\end{proposition}

\begin{proof}
By the definition of the polynomials $\mathcal{M}_{\mathbf{k,}m}^{\left(
p,q,\nu \right) }$, we can express
\begin{eqnarray*}
&&\left\langle \mathcal{M}_{\mathbf{k,}m}^{\left( p,q,\nu \right) },\mathcal{M}_{\mathbf{k}%
^{\prime },m^{\prime }}^{\left( p,q,\nu \right) }\right\rangle _{p,q,\nu } \\
&=&\mathfrak{e}_{p,q,\nu }^{M}\int_{\mathbb{U}^{d+1}}M_{m-n}^{\left(
p-n-\gamma,q+n+\gamma\right)}\left( t\right)M_{m^{\prime
}-n^{\prime}}^{\left(p-n^{\prime}-\gamma,q+n^{\prime}+\gamma\right)}\left( t\right) t^{\frac{%
^{n+n^{\prime }}}{2}} \\
&&\times P^{n}_{\mathbf{k}}\left( \frac{x}{\sqrt{t}}\right) P^{n^{\prime}}_{\mathbf{k}%
^{\prime }}\left( \frac{x}{\sqrt{t}}\right) (t-\Vert x\Vert ^{2})^{\nu -%
\frac{1}{2}}\frac{t^{q}}{\left( 1+t\right) ^{p+q}}\mathrm{d}x\mathrm{d}t \\
&=&a_{p-\gamma ,q+\gamma }\int\limits_{0}^{\infty }M_{m-n}^{\left(
p-n-\gamma,q+n+\gamma\right)}\left( t\right)M_{m^{\prime
}-n^{\prime}}^{\left(p-n^{\prime}-\gamma,q+n^{\prime}+\gamma\right)}\left( t\right) \frac{%
t^{q+\gamma +\frac{n+n^{\prime }}{2}}}{\left( 1+t\right) ^{p+q}}\mathrm{d}t \\
&&\times b_{\nu }^{\mathbb{B}}\int_{{\mathbb{B}}^{d}}P^{n}_{\mathbf{k}}\left(
y\right) P^{n^{\prime}}_{\mathbf{k}^{\prime }}\left( y\right) \left( 1-\left\Vert
y\right\Vert ^{2}\right) ^{\nu -\frac{1}{2}}\mathrm{d}y.
\end{eqnarray*}%
As  $M_{m-n}^{\left( p-n-\gamma ,q+n+\gamma \right) }\left( t\right) $ is
finitely orthogonal for $p>\nu +2m+\frac{d+1}{2}$ and $q>-\nu -\frac{
d+1}{2}$  and $P^{n}_{\mathbf{k}}\left( y\right) $ is an orthonormal basis, we find
\begin{eqnarray*}
&&\left\langle \mathcal{M}_{\mathbf{k,}m}^{\left( p,q,\nu \right) },\mathcal{M}_{\mathbf{k}%
^{\prime },m^{\prime }}^{\left( p,q,\nu \right) }\right\rangle _{p,q,\nu } \\
&=&a_{p-\gamma ,q+\gamma }\int\limits_{0}^{\infty }M_{m-n}^{\left(
p-n-\gamma,q+n+\gamma\right)}\left( t\right)M_{m^{\prime
}-n}^{\left(p-n-\gamma,q+n+\gamma\right)}\left( t\right)  \\
&&\times \frac{t^{q+n+\gamma }}{\left( 1+t\right) ^{p+q}}\mathrm{d}t~\delta
_{n,n^{\prime }}\delta _{\mathbf{k},\mathbf{k}^{\prime }} \\
&=&\frac{a_{p-\gamma ,q+\gamma }}{a_{p-n-\gamma ,q+n+\gamma }}%
h_{m-n}^{\left( p-n-\gamma ,q+n+\gamma \right) }~\delta _{m,m^{\prime }}\delta _{n,n^{\prime
}}\delta _{\mathbf{k},\mathbf{k}^{\prime }}.
\end{eqnarray*}
It remains to verify that the above orthogonal family
forms a basis.  Using the parity of  $P_{\mathbf{k}}^n$, it is seen that
$\mathcal{M}_{\mathbf{k},m}^{(p,q,\nu)}(x,t)$ is a polynomial of degree $m$ in $(x,t)$ variables.
Moreover, the orthogonality relation above, together
with the positivity of the squared norms, shows that
these polynomials are linearly independent. Since
\[
\dim {\mathcal{U}}_{n}^{d}({\mathsf{w%
}}_{\nu })
=
\binom{n+d-1}{n},
\]
the number of polynomials in this family is (see \cite{X6})
\[
\sum_{n=0}^m
\dim \mathcal{U}_n^d({\mathsf{w
}}_{\nu })
=
\sum_{n=0}^m
\binom{n+d-1}{n}
=
\binom{m+d}{m}
={\mathcal{U}}_{m}(\mathbb{U}^{d+1},\mathcal{W}_{p,q,\nu }).
\]
Hence, the set $\left \{ \mathcal{M}_{\mathbf{k,}m}^{\left( p,q,\nu \right) }\left( x,t\right)
:\left \vert \mathbf{k}\right \vert =n,~\,0\leq n\leq m\right \} $ forms an orthogonal basis of ${\mathcal{U}}_{m}(\mathbb{U}^{d+1},\mathcal{W}_{p,q,\nu })$.
\end{proof}

For $d=1$ orthonormal Gegenbauer polynomials on $[-1,1]$ are given by $\widetilde{C}_m^{(\nu)}(x)=(h_m^{\nu})^{-1/2}C_m^{(\nu)}(x)$ where $h_m^{\nu}=\frac{\nu (2\nu)_m}{(m+\nu)m!}$. With this normalization, the polynomials admit the following expression

$$
\mathcal{M}_{n,m}^{\left( p,q,\nu \right)}\left( x,t\right) =(h_n^{\nu})^{-1/2}M_{m-n}^{\left( p-n-\nu ,q+n+\nu \right) }\left(
t\right) t^{n/2}C_{n}^{(\nu) }\left( \frac{x}{\sqrt{t}}\right), \quad 0\leq n\leq m.
$$
To illustrate this, we consider the special case  $d=1,~p=95,~q=0$ and $\nu =1$,  as shown below:
\begin{eqnarray*}
\mathcal{M}_{0,0}^{\left( 95,0,1\right) }\left( x,t\right) 
&=&(h_0^{\nu})^{-1/2}M_{0}^{\left( 94,1\right) }\left( t\right) C_{0}^{\left(
1\right) }\left( \frac{x}{\sqrt{t}}\right) =1 \\
\mathcal{M}_{0,1}^{\left( 95,0,1\right) }\left( x,t\right) 
&=&(h_0^{\nu})^{-1/2}M_{1}^{\left( 94,1\right) }\left( t\right) C_{0}^{\left(
1\right) }\left( \frac{x}{\sqrt{t}}\right) =92t-2 \\
\mathcal{M}_{1,1}^{\left( 95,0,1\right) }\left( x,t\right) 
&=&(h_1^{\nu})^{-1/2}M_{0}^{\left( 93,2\right) }\left( t\right) t^{\frac{1}{2}%
}C_{1}^{\left( 1\right) }\left( \frac{x}{\sqrt{t}}\right) =2x \\
\mathcal{M}_{0,2}^{\left( 95,0,1\right) }\left( x,t\right) 
&=&(h_0^{\nu})^{-1/2}M_{2}^{\left( 94,1\right) }\left( t\right) C_{0}^{\left(
1\right) }\left( \frac{x}{\sqrt{t}}\right)=8190t^{2}-546t+6 \\
\mathcal{M}_{1,2}^{\left( 95,0,1\right) }\left( x,t\right) 
&=&(h_1^{\nu})^{-1/2}M_{1}^{\left( 93,2\right) }\left( t\right) t^{\frac{1}{2}%
}C_{1}^{\left( 1\right) }\left( \frac{x}{\sqrt{t}}\right)=182tx-6x
\\
\mathcal{M}_{2,2}^{\left( 95,0,1\right) }\left( x,t\right) 
&=&(h_2^{\nu})^{-1/2}M_{0}^{\left( 92,3\right) }\left( t\right) tC_{2}^{\left(
1\right) }\left( \frac{x}{\sqrt{t}}\right) =4x^{2}-t
\\
&&\vdots 
\end{eqnarray*}
These polynomials $\left\{ \mathcal{M}_{n,m}^{\left( 95,0,1\right) }\right\}
_{m=0}^{46}$ , $0\leq n\leq m,$ are finitely orthogonal with respect to the
weight function $\mathcal{W}_{95,0,1}\left( x,t\right) =(t-x^{2})^{\frac{1}{2}}\frac{1%
}{\left( 1+t\right) ^{95}}$ on the paraboloid. Indeed,%
\begin{eqnarray*}
&&\mathfrak{e}_{95,0,1}^{M}\int\limits_{{\mathbb{U}}^{2}}~\mathcal{M}_{n,m}^{\left( 95,0,1\right)
}(x,t)\mathcal{M}_{n^{\prime },m^{\prime }}^{\left( 95,0,1\right)
}(x,t)(t-x^{2})^{\frac{1}{2}}\frac{1}{\left( 1+t\right) ^{95}}\mathrm{d}x%
\mathrm{d}t \\
&=&\frac{a_{94,1}}{a_{94-n,n+1}}h_{m-n}^{\left( 94-n,n+1\right) }\delta
_{n,n^{\prime }}\delta _{m,m^{\prime }}.
\end{eqnarray*}%

\subsubsection{Differential Relations}
We shall use the following notation for the Euler operator and the Laplacian
\[
\mathcal{E}_x := \langle x,\nabla_x\rangle
= \sum_{j=1}^{d} x_j{\partial_ {x_j}},\quad \Delta_x := \sum_{j=1}^{d}{\partial^2_{x_j}}
\]
where ${\partial_ {x_j}}:=\frac{\partial}{\partial{ x_j}}.$
Let us first present an auxiliary lemma before stating the differential equation for the polynomials $\mathcal{M}_{\mathbf{k},m}^{(p,q,\nu)}(x,t)$.
\begin{lemma} \label{Lemma1} \cite{X6}
Let $\  \mathbb{P}_{n}=\left \{  P^{n}_{\mathbf{k}}:|\mathbf{k}|=n\right \}  $ be an
orthonormal basis of $\ {\mathcal{U}}_{n}^{d}({\mathsf{w}%
}_{\nu})$, and define the homogeneous polynomial of degree $n$ in its
variables%
\[
\mathcal{H}\left(  x,t\right)  =t^{n/2}P_{\mathbf{k}}^{n}\left(  \frac{x}{\sqrt{t}}\right).
\]
Here, $x$ and $t$ are independent variables, and all partial derivatives with
respect to $t$ are taken with $x$ held fixed. Then, the following results are satisfied
\begin{equation}
\left(2 t\partial_{t}+\mathcal{E}_{x}\right)  \mathcal{H}\left(  x,t\right)  =n\mathcal{H}\left(
x,t\right)  ,\label{L.2}%
\end{equation}
\begin{equation}
\left( 2 t\partial_{t}^{2}+\mathcal{E}_{x}\partial_{t}\right)  \mathcal{H}\left(  x,t\right)
=\left(  n-2\right)  \partial_{t}\mathcal{H}\left(  x,t\right)  ,\label{L.4}%
\end{equation}
\begin{equation}
\left(  t\Delta_{x}-\mathcal{E}_{x}^{2}-\left(  2\nu+d-1\right)  \mathcal{E}_{x}\right)
\mathcal{H}\left(  x,t\right)  =-n\left(  n+2\nu+d-1\right)  \mathcal{H}\left(  x,t\right),
\label{L.6}%
\end{equation}
and
\begin{equation}
\left[  t\partial_{t}^{2}\mathcal{H}\left(  x,t\right)  +\left(  \mathcal{E}_{x}+\nu+\tfrac{d+1}{2}\right)
\partial_{t}\mathcal{H}\left(  x,t\right)  \right]  =-\frac{1}{4}\Delta_{x}\mathcal{H}\left(  x,t\right)
.\label{L.5}
\end{equation}
\end{lemma}

\begin{proof}

The polynomial $\mathcal{H}\left(  x,z^{2}\right)$ is homogeneous of degree $n$ in the variables $(x, z)$. Thus, setting  $t = z^{2}$, identity  (\ref{L.2}) follows directly from Euler's formula for homogeneous polynomials. Furthermore, since $\sqrt{t}\frac{\partial}{\partial t}\mathcal{H}(x,t)=\frac{\partial}{\partial z}\mathcal{H}(x,z^{2})$, the latter is homogeneous of degree $n-1$ in $(x, z)$. Applying (\ref{L.2}) to $\frac{\partial}{\partial t}\mathcal{H}$ and simplifying the resulting expression yields  (\ref{L.4}). Also, the differential equation (\ref{diffop}) for $P^{n}_{\mathbf{k}}$ gives
\begin{equation*}
\left(  t\Delta_{x}-\mathcal{E}_{x}^{2}-\left(  2\nu+d-1\right)  \mathcal{E}_{x}\right)
\mathcal{H}\left(  x,t\right)  =-n\left(  n+2\nu+d-1\right)  \mathcal{H}\left(  x,t\right).
\end{equation*}
Using (\ref{L.2}) and (\ref{L.4}), it follows
\begin{align*}
& \left[  t\partial_{t}^{2}\mathcal{H}\left(  x,t\right)  +\left(  \mathcal{E}_{x}+\nu+\frac{d+1}{2}\right)
\partial_{t}\mathcal{H}\left(  x,t\right)  \right]  \\
& =\frac{1}{4}t^{-1}\left[  n\left(  n+2\nu+d-1\right)  -\mathcal{E}_{x}^{2}-(2\nu+d-1)\mathcal{E}_{x}%
\right]  \mathcal{H}\left(  x,t\right)  \\
& =-\frac{1}{4}\Delta_{x}\mathcal{H}\left(  x,t\right).
\end{align*}

\end{proof}

In the next theorem, we will show that for $q=0$ the polynomials $\mathcal{M}_{\mathbf{k},m}^{(p,q,\nu)}$ are solutions of a second order
differential equation.

\begin{theorem}\label{equ-cone}
Define a differential operator
\begin{eqnarray*}
\mathcal{K}_{p,\nu}:=t(1+t)\partial _{t}^{2}+\left( 1+t\right) \mathcal{E}_x \partial _{t}+\frac{1}{4}\left(
1+t\right) \Delta_{x} \\
+\left( \nu +\frac{d+1}{2}\right) \left( 1+t\right) \partial _{t}+
\frac{1-p}{2}\left( 2t\partial _{t}+\mathcal{E}_x \right)
\end{eqnarray*}
 for $(x,t)\in {\mathbb{U}}^{d+1}.$ For $m=0,1,2,...; n=0,1,...,m$, the polynomials  $u=\mathcal{M}_{\mathbf{k},m}^{(p,0,\nu)}(x,t)$ satisfy
the differential equation 
\begin{eqnarray*}
\mathcal{K}_{p,\nu}u=\left[ m\left( m-p+\nu +\frac{d+1}{2}\right) -n\left( m+\nu +\frac{d-p}{2}%
\right) \right] u.
\end{eqnarray*}

\begin{proof}
In view of the definition of  $\mathcal{M}_{\mathbf{k,}m}^{\left( p,q,\nu \right) }\left(
x,t\right) $, it is enough to take $u=\mathcal{M}_{\mathbf{k,}m}^{\left( p,0,\nu \right) }\left( x,t\right) $ in (\ref{polM on the cone}). To simplify the presentation, we consider
\begin{equation*}
u\left( x,t\right) =f\left( t\right) \mathcal{H}\left( x,t\right) ,
\end{equation*}%
where $f\left( t\right) =M_{m-n}^{\left(
p-n-\gamma,q+n+\gamma\right)
}\left( t\right)$ and $\mathcal{H}\left( x,t\right) =t^{n/2}P_{\mathbf{k}}^{n}\left(
\frac{x}{\sqrt{t}}\right) .$ We use the identities in Lemma \ref{Lemma1} for $\mathcal{H}\left( x,t\right) =t^{n/2}P_{\mathbf{k}}^{n}\left(
\frac{x}{\sqrt{t}}\right) .$ 
The differential equation for the finite polynomial $M_{m}^{\left( p,q\right) }$ shows that $f$ satisfies the
following equation 
\begin{eqnarray}
&&t\left( 1+t\right) f^{\prime \prime }+\left( \left( 2-p+n+\gamma \right)
t+n+\gamma +1\right) f^{\prime }  \label{difeq_g} \\
&=&\left( m-n\right) \left( m-p+\gamma +1\right) f.  \notag
\end{eqnarray}%
Differentiating $u$ yields
\begin{eqnarray*}
&&t\left( 1+t\right) u_{tt}+\left( 1+t\right)\mathcal{E}_x u_{t} \\
&=&t\left( 1+t\right) f^{\prime \prime }\left( t\right) \mathcal{H}\left( x,t\right)
+\left( 1+t\right) f^{\prime }\left( t\right) \left( 2t\partial_t+\mathcal{E}_x \right) \mathcal{H}\left(
x,t\right)  \\
&&+\left( 1+t\right) f\left( t\right) \left(\mathcal{E}_x \partial_t +t
\partial_{t} ^{2} \right) \mathcal{H}\left( x,t\right).
\end{eqnarray*}%
By means of (\ref{L.2}) and the differential equation  (\ref{difeq_g}), it becomes
\begin{eqnarray*}
&&t\left( 1+t\right) u_{tt}+\left( 1+t\right)\mathcal{E}_x u_{t} \\
&&+\left( \left( 2-p+\gamma \right) t+\gamma +1\right) f^{\prime }\left(
t\right) \mathcal{H}\left( x,t\right)  \\
&=&\left( m-n\right) \left( m-p+\gamma +1\right) u \\
&&+\left( 1+t\right) f\left( t\right) \left(\mathcal{E}_x \partial_t +t
\partial_{t} ^{2} \right) \mathcal{H}\left( x,t\right) .
\end{eqnarray*}%
By adding and subtracting the term $\left( \left( 2-p+\gamma \right)
t+\gamma +1\right) f\left( t\right) \frac{\partial }{\partial t} \mathcal{H}\left(
x,t\right) $ in the last equation, we get 
\begin{eqnarray}
&&t\left( 1+t\right) u_{tt}+\left( 1+t\right)\mathcal{E}_x u_{t}+\left( \left( 2-p+\gamma \right) t+\gamma +1\right)
u_{t}  \label{eq} \\
&=&\left( m-n\right) \left( m-p+\gamma +1\right) u+\left( 1-p\right)
tf\left( t\right) \partial_{t}\mathcal{H}\left( x,t\right)   \notag \\
&&+\left( 1+t\right) f\left( t\right) \left[ t\partial_{t} ^{2} +\left(\mathcal{E}_x
+\gamma +1\right) \partial_{t} \right]\mathcal{H}\left( x,t\right)  . 
\notag
\end{eqnarray}
Making use of (\ref{L.5}) and (\ref{L.2}) on the right hand side of (\ref{eq}), we conclude that
\begin{eqnarray*}
&&t\left( 1+t\right) u_{tt}+\left( 1+t\right) \mathcal{E}_x u_{t}+\frac{1}{4}\left( 1+t\right) \Delta _{x}u+\left(
1+\gamma \right) \left( 1+t\right) u_{t} \\
&&+\left( 1-p\right) tu_{t}+\frac{\left( 1-p\right) }{2}\mathcal{E}_x u \\
&=&\left( \left( m-n\right) \left( m-p+\gamma +1\right) +\frac{\left(
1-p\right) }{2}n\right) u.
\end{eqnarray*}
By means of the following identity
\begin{equation}
 \left( m-n\right) \left( m-p+\nu +\tfrac{d+1}{2}\right) +\tfrac{\left(
1-p\right) }{2}n=m\left( m-p+\nu +\tfrac{d+1}{2}\right) -n\left(
m+\nu +\tfrac{d-p}{2}\right),  \label{B}
\end{equation}%
we complete the proof.
\end{proof}
\end{theorem}

\begin{theorem}
\label{rec-M1} For the polynomials $\mathcal{M}_{\mathbf{k,}%
m}^{\left( p,q,\nu \right) }\left( x,t\right) $, the following
three-term recurrence relation holds for $m=0,1,...;{} n=0,1,...,m$
\begin{align*}
 &\left(p-m-\nu -\tfrac{d+1}{2}\right)\left( p+n-2m-\nu -\tfrac{d-1}{2}\right)\mathcal{M}_{\mathbf{k,}m+1}^{(p,q,\nu) }\left( x,t\right)  \\
 &= \left\{ \left( p+n-2m-\nu -\tfrac{d+1}{2}\right) \left(
p+n-2m-\nu -\tfrac{d+3}{2}\right) \left( p+n-2m-\nu -\tfrac{d-1}{2}\right) t\right.  \notag \\
 &+\left( p+n-2m-\nu -\tfrac{d+1}{2}\right) \left( 2m-2n\right) \left( m-n+1\right)\notag \\
 & \left. -\left( p+n-2m-\nu -\tfrac{d+1}{2}\right) \left(p-n-\nu -\tfrac{d-1}{2}\right) \left( q+2m-n+\nu +\tfrac{d+1}{2}\right)\right\}\mathcal{M}_{\mathbf{k,}m}^{(p,q,\nu) }\left( x,t\right)  \notag \\
 &-\left( m-n\right) \left( p+n-2m-\nu -\tfrac{d+3}{2}\right)\left( p+q-m+n\right) \left( q+m+\nu +\tfrac{d-1}{2}\right)  \mathcal{M}_{\mathbf{k,}m-1}^{(p,q,\nu) }\left( x,t\right) \notag
\end{align*}
where $\mathcal{M}_{\mathbf{k},-1}^{(p,q,\nu)}(x,t)=0$ and $\mathcal{M}_{\mathbf{k},m-1}^{(p,q,\nu)}(x,t)=0$ for $|\mathbf{k}|=m$, so that the last term vanishes when $m=n$.

\end{theorem}

\begin{proof}
Replacing $m, p, q$ and $x$ in (\ref{recurrenceM}) by $m-n, p-n-\gamma, q+n+\gamma$ and $t$, respectively,  yields the corresponding relation
\begin{align*}
& \left(  p-m-\gamma-1\right)  \left(  p+n-2m-\gamma \right)  M_{m-n+1}%
^{\left(  p-n-\gamma,q+n+\gamma \right)  }\left(  t\right) 
\\
& =\left \{  \left(  p+n-2m-\gamma-1\right)  \left(  p+n-2m-\gamma-2\right)
\left(  p+n-2m-\gamma \right)  t\right.  \nonumber \\
& +\left.  2\left(  p+n-2m-\gamma-1\right)  \left(  m-n\right)  \left(
m-n+1\right)  \right.  \nonumber \\
& -\left.  \left(  p+n-2m-\gamma-1\right)  \left(  p-n-\gamma \right)  \left(
q-n+2m+\gamma+1\right)  \right\}  M_{m-n}^{\left(  p-n-\gamma,q+n+\gamma
\right) }\left(  t\right)  \nonumber \\
& -\left(  m-n\right)  \left(  p+n-2m-\gamma-2\right)  \left(
p+q-m+n\right)  \left(  q+\gamma+m\right)  M_{m-n-1}^{\left(
p-n-\gamma,q+n+\gamma \right)  }\left(  t\right)  \nonumber
\end{align*}
where $\gamma=\nu+\frac{d-1}{2}$. Multiplying both sides by $t^{\frac{n}{2}}P_{\mathbf{k}}^{n}\left( \frac{x}{%
\sqrt{t}}\right) $ then gives the desired relation.
\end{proof}

\begin{theorem}
\label{rec-M2}  The polynomials $\mathcal{M}_{\mathbf{k,}%
m}^{\left( p,q,\nu \right) }\left( x,t\right) $ satisfy the following recurrence relation for $m=0,1,...;{} n=0,1,...,m$
\begin{eqnarray}
&&\mathcal{M}_{\mathbf{k,}m+1}^{(p,q,\nu) }\left( t\right)  \notag \\
&=&\left( (p-n-\nu -\tfrac{d+3}{2})t-q-n-\nu -\tfrac{d+1}{2}\right) \mathcal{M}_{\mathbf{k,}m}^{(p-2,q+1,\nu) }\left( t\right)
\label{recurrenceM1.2} \\
&&-\left( m-n\right) \left( p-m-\nu -\tfrac{d+5}{2}\right)
t(t+1)\mathcal{M}_{\mathbf{k,}m-1}^{(p-4,q+2,\nu) }\left( t\right). \notag
\end{eqnarray}
where $\mathcal{M}_{\mathbf{k},-1}^{(p-4,q+2,\nu)}(x,t)=0$ and $\mathcal{M}_{\mathbf{k},m-1}^{(p-4,q+2,\nu)}(x,t)=0$ for $|\mathbf{k}|=m$, so that the last term vanishes when $m=n$.
\end{theorem}

\begin{proof}
Substituting $m\rightarrow m-n$, $p\rightarrow p-n-\nu -\frac{d-1}{2}$, $q\rightarrow q+n+\nu +\frac{d-1}{2}$, and $x\rightarrow t$ in
(\ref{recurrenceM2}) gives the next relation
\begin{eqnarray*}
&&M_{m-n+1}^{\left( p-n-\nu -\frac{d-1}{2},q+n+\nu +\frac{d-1}{2}\right) }\left( t\right) \\
&=&\left( (p-n-\nu -\tfrac{d+3}{2})t-(q+n+\nu +\tfrac{d+1}{2})\right) M_{m-n}^{\left( p-n-\nu -\frac{d+3}{2},q+n+\nu +\frac{d+1}{2}\right) }\left( t\right) \\
&&-\left( m-n\right) \left( p-m-\nu -\tfrac{d+5}{2}\right)
t(t+1)~M_{m-n-1}^{\left( p-n-\nu -\frac{d+7}{2},q+n+\nu +\frac{d+3%
}{2}\right) }\left( t\right).
\end{eqnarray*}%
If we multiply both sides by $t^{\frac{n}{2}}P_{\mathbf{k}}^{n}\left( \frac{x}{%
\sqrt{t}}\right) $, we obtain the relation (\ref{recurrenceM1.2}).
\end{proof}

\begin{remark}
In the above recurrence relations, the index $m$ changes, whereas  $\mathbf{k}$ is fixed, and thus $n=|\mathbf{k}|$ remains constant. Since the factor $t^{n/2}P_{\mathbf{k}}^n(x/\sqrt{t})$ is unaffected by the recurrence, the relations are obtained directly from the corresponding univariate recurrence formulas (\ref{recurrenceM}) and (\ref{recurrenceM2}). It is also important to distinguish the finite range of orthogonality from the algebraic validity of the recurrence relation. For fixed  $p,q,\nu$, and $d$, the orthogonality property holds only for degrees
\[
0 \leq m \leq I_{\max}^{(1)}.
\]
In contrast, the recurrence relations remain valid as a polynomial identity for every $m\geq n$, provided that its coefficients are well defined. For certain parameter values, the leading coefficient may vanish, resulting in a reduction of the polynomial degree.
\end{remark}

\subsubsection{Limit Relations}

We next establish a limiting relation connecting the finite orthogonal polynomials $\mathcal{M}_{\mathbf{k,}%
m}^{\left( p,q,\nu \right) }\left( x,t\right) $ on the solid paraboloid  to the Laguerre polynomials ${\mathsf{L}}_{{\mathbf{k}},m}^{q,\nu }(x,t)$ on the solid paraboloid. 

Under the simultaneous scaling $x\rightarrow x/\sqrt{p}$ and $t\rightarrow t/p$, the weight satisfies
\begin{equation*}
\mathcal{W}_{p,q,\nu}\left(\frac{x}{\sqrt{p}},\frac{t}{p}\right)=p^{-(\nu+q-\frac{1}{2})}
(t-\|x\|^2)^{\nu-\frac12}t^q
\left(1+\frac{t}{p}\right)^{-(p+q)}.
\end{equation*}
Consequently, we have
\begin{equation*}
\lim_{p\to\infty}p^{\nu+q-\frac{1}{2}}
\mathcal{W}_{p,q,\nu}\left(\frac{x}{\sqrt{p}},\frac{t}{p}\right)
=(t-\|x\|^2)^{\nu-\frac12}t^qe^{-t}\\
=:\mathcal{W}_{q,\nu}^{L}(x,t),
\end{equation*}
which gives the weight function for the Laguerre polynomials on the paraboloid. Furthermore, the normalization constant is given by
\[
\mathfrak{e}_{p,q,\nu}^{M}
=b_{\nu }^{\mathbb{B}}\times a_{p-\nu -\frac{d-1}{2},q+\nu +\frac{d-1}{2}},
\qquad
a_{u,v}
=\frac{\Gamma(u+v)}
{\Gamma(u-1)\Gamma(v+1)},
\]
from which, it follows
\[
\frac{\mathfrak{e}_{p,q,\nu}^{M}}{p^{q+\nu+\frac{d+1}{2}}}
=
\frac{b_{\nu }^{\mathbb{B}}}{\Gamma(q+\nu+\frac{d+1}{2})}
\frac{\Gamma(p+q)}
{\Gamma(p-\nu-\frac{d+1}{2})\,p^{q+\nu+\frac{d+1}{2}}}.
\]
To evaluate the limit as $p\to\infty$, we use the standard asymptotic formula for the ratio of Gamma function (see \cite{abra})
\begin{equation}
\frac{\Gamma(p+\alpha)}{\Gamma(p+\beta)}
\sim p^{\alpha-\beta},
\qquad p\to\infty.\label{asym}
\end{equation}
Therefore, we obtain
$$
\lim_{p\to\infty}
\frac{\mathfrak{e}_{p,q,\nu}^{M}}{p^{q+\nu+\frac{d+1}{2}}}
=
\frac{b_{\nu }^{\mathbb{B}}}{\Gamma(q+\nu+\frac{d+1}{2})},
$$
which gives the asymptotic behavior of the normalization constant as $p\to\infty$, with $q, \nu$, and $d$ fixed and this is the normalization constant for the Laguerre polynomials on the solid paraboloid.\\
\begin{theorem}\label{limit-theorem}
Let $q,\nu,m$, and $\mathbf{k}$ be fixed, with $n=|\mathbf{k}|\le m$. In the limit as $p\to\infty$, we introduce the scaled variables $x/\sqrt{p}$ and $t/p$. Then, the limit relation between $\mathcal{M}_{\mathbf{k,}%
m}^{\left( p,q,\nu \right) }\left( x,t\right) $ and ${\mathsf{L}}_{{\mathbf{k%
}},m}^{q,\nu }(x,t)$ holds
\begin{equation}
\underset{p\rightarrow \infty }{\lim }p^{\frac{n}{2}}\mathcal{M}_{\mathbf{k,}%
m}^{\left( p,q,\nu \right) }\left( \frac{x}{\sqrt{p}},\frac{t}{p}\right)
=\left( -1\right) ^{m-n}\left( m-n\right) !{\mathsf{L}}_{{\mathbf{k}}%
,m}^{q,\nu }(x,t) \label{limit-cone} 
\end{equation}
with the limit understood in the coefficientwise sense.
\end{theorem}

\begin{proof}
It follows from the Rodrigues formula (\ref{M-Rod}) and the limit relation (\ref{limit}%
)
\begin{eqnarray*}
&&\underset{p\rightarrow \infty }{\lim }M_{m-n}^{\left(
p-n-\gamma ,q+n+\gamma \right) }\left( \frac{t}{p}\right) \\
&=&\left( -1\right) ^{m-n}\underset{p\rightarrow \infty }{\lim }\frac{\left(
1+t/p\right) ^{p+q}}{t^{q+n+\gamma }}\frac{d^{m-n}\left( t^{m+q+\gamma
}\left( 1+t/p\right) ^{m-n-p-q}\right) }{dt^{m-n}} \\
&=&\left( -1\right) ^{m-n}t^{-\left( q+n+\gamma \right) }e^{t}\frac{%
d^{m-n} }{dt^{m-n}}\left( t^{m+q+\gamma }e^{-t}\right) \\
&=&\left( -1\right) ^{m-n}\left( m-n\right) !L_{m-n}^{q+n+\gamma }\left(
t\right) ,
\end{eqnarray*}%
from which, we conclude that%
\begin{eqnarray*}
\underset{p\rightarrow \infty }{\lim }p^{\frac{n}{2}}\mathcal{M}_{\mathbf{k,}%
m}^{\left( p,q,\nu \right) }\left( \frac{x}{\sqrt{p}},\frac{t}{p}\right)
&=&\left( -1\right) ^{m-n}\left( m-n\right) !L_{m-n}^{q+n+\gamma }\left(
t\right) t^{\frac{n}{2}}P_{\mathbf{k}}^{n}\left( \frac{x}{\sqrt{t}}\right) \\
&=&\left( -1\right) ^{m-n}\left( m-n\right) !{\mathsf{L}}_{{\mathbf{k}}%
,m}^{q,\nu }(x,t)
\end{eqnarray*}
where $\gamma=\nu+\frac{d-1}{2}$.
\end{proof}

\begin{remark}
Since  the squared norm $\mathcal{M}_{\mathbf{k,}m}^{\left( p,q,\nu \right) }(x,t)$ in Proposition \ref{Mpoly_def} is given as
\begin{equation*}
\mathcal{H}_{m,n}^{\left( p,q,\nu \right) }=\frac{a_{p-\gamma ,q+\gamma}}{%
a_{p-n-\gamma ,q+n+\gamma }}h_{m-n}^{\left( p-n-\gamma ,q+n+\gamma \right) },
\end{equation*}
as a result of Theorem \ref{limit-theorem}, using the gamma-ratio asymptotic formula (\ref{asym}), we have
\begin{equation*}
\lim_{p\to\infty}p^{n}
\mathcal{H}_{m,n}^{\left( p,q,\nu \right) }=
(m-n)!(q+\nu+\tfrac{d+1}{2})_m
\end{equation*}
from ( \ref{Lagu-norm}), we obtain
$$
\lim_{p\to\infty}p^{n}
\mathcal{H}_{m,n}^{\left( p,q,\nu \right) }
=(m-n)!^2
\left\|\mathsf L_{\mathbf{k},m}^{q,\nu}\right\|^{2}.
$$
\end{remark}

\begin{remark}
The differential equation for the Laguerre polynomials on the solid paraboloid can be derived from this limit relation. Indeed, applying the substitutions $t\rightarrow \frac{t}{p
}$ and $x\rightarrow \frac{x}{\sqrt{p}
}$ in Theorem \ref{equ-cone} and taking the limit as $p\rightarrow \infty$ after multiplying both sides by $p^{\frac{n}{2}-1}$, we
obtain the differential equation given by (\ref{equ-Laguerre}) for Laguerre polynomials $u={\mathsf{L}}_{{%
\mathbf{k}},m}^{0,\nu }(x,t)$ on the paraboloid
\begin{equation}
\left[ t\partial _{t}^{2}+\mathcal{E}_x \partial _{t}+\frac{1}{4}\Delta _{x}-\frac{1}{2}\mathcal{E}_x+(\nu+\tfrac{d+1}{2}-t)\partial _{t} \right]u=-\left( m-\frac{n}{2}\right) u.
\end{equation}
\end{remark}

\begin{remark}
Substituting $x\rightarrow \frac{x}{\sqrt{p}}$ and $t\rightarrow \frac
{t}{p}$ in Theorem \ref{rec-M1} and Theorem \ref{rec-M2}, and then multiplying $p^{\frac{n}{2}-2}$ and $p^{\frac{n}{2}}$, respectively, and letting
$p\rightarrow \infty$ $,$ we obtain the recurrence relations for Laguerre
polynomials ${\mathsf{L}}_{{\mathbf{k}},m}^{\left(  q,\nu \right)  }(x,t)$ on
the paraboloid
\[
(m-n+1){\mathsf{L}}_{{\mathbf{k}},m+1}^{\left(  q,\nu \right)  }%
(x,t)=(2m-n+q+\gamma-t+1){\mathsf{L}}_{{\mathbf{k}},m}^{\left(  q,\nu \right)
}(x,t)-(m+q+\gamma){\mathsf{L}}_{{\mathbf{k}},m-1}^{\left(  q,\nu \right)  }(x,t)
\]
and 
\[
(m-n+1){\mathsf{L}}_{{\mathbf{k}},m+1}^{\left(  q,\nu \right)  }%
(x,t)=(q+n+\gamma-t+1){\mathsf{L}}_{{\mathbf{k}},m}^{\left(  q+1,\nu \right)
}(x,t)-t{\mathsf{L}}_{{\mathbf{k}},m-1}^{\left(  q+2,\nu \right)  }(x,t)
\]
where $\gamma=\nu+\frac{d-1}{2}$.
\end{remark}

\subsection{Second finite OPs on the paraboloid}

We consider the weight function 
\begin{equation}
\mathcal{W}_{p,\nu }\left( x,t\right) =(t-\Vert x\Vert ^{2})^{\nu -\frac{1}{2%
}}t^{-p}e^{-1/t}  \label{1}
\end{equation}%
on the solid paraboloid ${\mathbb{U}}^{d+1},$ along with the corresponding
inner product%
\begin{equation*}
\left\langle f,g\right\rangle _{p,\nu }=\mathfrak{e}_{p,\nu }^{N}\int_{%
\mathbb{U}^{d+1}}f\left( x,t\right) g\left( x,t\right) \mathcal{W}_{p,\nu
}\left( x,t\right) \mathrm{d}x\mathrm{d}t
\end{equation*}%
where $\mathfrak{e}_{p,\nu }^{N}$ is the normalization constant such that $%
\left\langle 1,1\right\rangle _{p,\nu }=1.$ The weight function $\mathcal{W}%
_{p,\nu }\left( x,t\right) $ is positive in the interior of the paraboloid and
its integral over the paraboloid can be written using the change of variables $x=\sqrt{t}y$ in the form
\begin{eqnarray*}
&&\int_{\mathbb{U}^{d+1}}\mathcal{W}_{p,\nu }\left( x,t\right) \mathrm{d}x%
\mathrm{d}t \\
&=&\left( \int_{\mathbb{B}^{d}}(1-\Vert y\Vert ^{2})^{\nu -\frac{1}{2}}%
\mathrm{d}y\right) \int_{0}^{\infty }t^{-\left( p-\nu -\frac{d-1}{2}\right)
}e^{-1/t}\mathrm{d}t.
\end{eqnarray*}%
While the first integral is finite for $\nu >-\frac{1}{2},$  the second  integral is finite when
\begin{equation*}
p>\nu +\frac{d+1}{2}.
\end{equation*}%
The normalization constant is defined by $\mathfrak{e}_{p,\nu }^{N}=b_{\nu
}^{\mathbb{B}}~\mathsf{\times ~}a_{p-\nu -\frac{d-1}{2}},$ where  $b_{\nu }^{\mathbb{B}}$ is as in (\ref{cons-ball}) and
\begin{equation*}
a_{p}=\frac{1}{\Gamma \left( p-1\right) };\text{ }p>1,
\end{equation*}
is defined by (\ref{Def:normcons N}).

Let ${\mathcal{U}}_{m}^{d+1}(\mathcal{W}_{p,\nu }):={\mathcal{U}}_{m}({%
\mathbb{U}}^{d+1},\mathcal{W}_{p,\nu })$ be the space of orthogonal
polynomials of exactly degree $m$ with respect to the inner product ${%
\langle }.,.{\rangle }_{p,\nu }$.

\subsubsection{Second finite orthogonal structures on the paraboloid}

The second class of finite polynomials on the solid paraboloid can be
defined using univariate finite orthogonal polynomials $N_{m}^{\left(
p\right) }(x)$ and orthogonal polynomials on the unit ball in the following Proposition.
\begin{proposition}
Let ${\mathbb{P}}_{n}=\{P^{n}_{\mathbf{k}}:|{\mathbf{k}}|=n\}$
be an orthonormal basis for ${\mathcal{U}}_{n}({\mathbb{B}}^{d},{\mathsf{w%
}}_{\nu })$ consisting of polynomials with the following parity property: each polynomial is even in every variable when $n$ is even and odd in every variable when $n$ is odd, and set $\gamma =\nu +\frac{d-1}{2}.$ For $n\leq m
$, define%
\begin{equation}
\mathcal{N}_{\mathbf{k,}m}^{\left( p,\nu \right) }\left( x,t\right)
=N_{m-n}^{\left( p-n-\gamma \right) }\left( t\right) t^{\frac{n}{2}}P_{%
\mathbf{k}}^{n}\left( \frac{x}{\sqrt{t}}\right) ,\text{\quad }\left\vert 
\mathbf{k}\right\vert =n,~0\leq n\leq m.  \label{finite N}
\end{equation}%
For fixed paramaters $p$, $\nu ,$ and $d,$ define%
\begin{equation*}
I_{\max }^{\left( 2\right) }=\max \left\{ m\in {\mathbb{N}}_{0}:\nu +2m+%
\frac{d+1}{2}<p\right\} .
\end{equation*}%
Then set $\left\{ \mathcal{N}_{\mathbf{k,}m}^{\left( p,\nu \right) }\left(
x,t\right) :\left\vert \mathbf{k}\right\vert =n,~\,0\leq n\leq m\right\} $
constitutes an orthogonal basis of ${\mathcal{U}}%
_{m}({\mathbb{U}}^{d+1},\mathcal{W}_{p,\nu })$, satisfying the orthogonality
relation 
\begin{equation*}
\left\langle \mathcal{N}_{\mathbf{k,}m}^{\left( p,\nu \right) },\mathcal{N}_{%
\mathbf{k}^{\prime },m^{\prime }}^{\left( p,\nu \right) }\right\rangle
_{p,\nu }=\mathcal{H}_{m,n}^{\left( p,\nu \right) }\delta _{m,m^{\prime
}}\delta _{n,n^{\prime }}\delta _{\mathbf{k},\mathbf{k}^{\prime }}
\end{equation*}%
for all integers $0\leq m,m^{\prime }\leq I_{\max }^{\left( 2\right) }$ where the squared norm $%
\mathcal{H}_{m,n}^{\left( p,\nu \right) }$ is given by 
\begin{equation*}
\mathcal{H}_{m,n}^{\left( p,\nu \right) }=\frac{a_{p-\gamma }}{a_{p-n-\gamma
}}h_{m-n}^{\left( p-n-\gamma \right) },
\end{equation*}%
with $a_{p}$ and $h_{m}^{\left( p\right) }$ defined as in (\ref{Def:normcons N}) and (\ref{normN}), respectively.
\end{proposition}

\begin{proof}
By the definition of the polynomials $\mathcal{N}_{\mathbf{k,}m}^{\left(
p,\nu \right) },$ we can express
\begin{eqnarray*}
&&\left\langle \mathcal{N}_{\mathbf{k,}m}^{\left( p,\nu \right) },\mathcal{N}%
_{\mathbf{k}^{\prime },m^{\prime }}^{\left( p,\nu \right) }\right\rangle
_{p,\nu } =\mathfrak{e}_{p,\nu }^{N}\int_{\mathbb{U}^{d+1}}N_{m-n}^{\left(
p-n-\gamma \right) }\left( t\right) N_{m^{\prime }-n^{\prime }}^{\left(
p-n^{\prime }-\gamma \right) }\left( t\right) t^{\frac{^{n+n^{\prime }}}{2}}
\\
&&\times P_{\mathbf{k}}^{n}\left( \frac{x}{\sqrt{t}}\right) P_{\mathbf{k}%
^{\prime }}^{n^{\prime }}\left( \frac{x}{\sqrt{t}}\right) (t-\Vert x\Vert
^{2})^{\nu -\frac{1}{2}}t^{-p}e^{-1/t}\mathrm{d}x\mathrm{d}t \\
&=&a_{p-\gamma }\int\limits_{0}^{\infty }N_{m-n}^{\left( p-n-\gamma \right)
}\left( t\right) N_{m^{\prime }-n^{\prime }}^{\left( p-n^{\prime }-\gamma
\right) }\left( t\right) t^{-p+\gamma +\frac{n+n^{\prime }}{2}}e^{-1/t}%
\mathrm{d}t \\
&&\times b_{\nu }^{\mathbb{B}}\int_{{\mathbb{B}}^{d}}P_{\mathbf{k}%
}^{n}\left( y\right) P_{\mathbf{k}^{\prime }}^{n^{\prime }}\left( y\right)
\left( 1-\left\Vert y\right\Vert ^{2}\right) ^{\nu -\frac{1}{2}}\mathrm{d}y.
\end{eqnarray*}%
In view of the finitely orthogonality of $N_{m-n}^{\left( p-n-\gamma \right) }\left( t\right) $ for $p>\nu +2m+\frac{d+1}{2}$ and the orthonormality of $P_{\mathbf{k}}^{n}\left(y\right)$,  we arrive at
\begin{eqnarray*}
&&\left\langle \mathcal{N}_{\mathbf{k,}m}^{\left( p,\nu \right) },\mathcal{N}%
_{\mathbf{k}^{\prime },m^{\prime }}^{\left( p,\nu \right) }\right\rangle
_{p,\nu } =a_{p-\gamma }\int\limits_{0}^{\infty }N_{m-n}^{\left( p-n-\gamma \right)
}\left( t\right) N_{m^{\prime }-n}^{\left( p-n-\gamma
\right) }\left( t\right)  t^{-p+\gamma +n}e^{-1/t}\mathrm{d}t~\delta
_{n,n^{\prime }}\delta _{\mathbf{k},\mathbf{k}^{\prime }} \\
&=&\frac{a_{p-\gamma }}{a_{p-n-\gamma }}h_{m-n}^{\left( p-n-\gamma \right)
}~\delta _{m,m^{\prime }}\delta _{n,n^{\prime }}\delta _{\mathbf{k},\mathbf{k%
}^{\prime }}.
\end{eqnarray*}
\end{proof}

For $d=1$, the polynomials admit the following expression
\begin{equation*}
\mathcal{N}_{n,m}^{\left( p,\nu \right) }\left( x,t\right)
=(h_n^{\nu})^{-1/2}N_{m-n}^{\left( p-n-\nu \right) }\left( t\right)
t^{n/2}C_{n}^{\left( \nu \right) }\left( \dfrac{x}{\sqrt{t}}\right) ,\text{ }%
0\leq n\leq m.
\end{equation*}
To illustrate this, we consider the special case $d=1$, $p=103$ and $\nu =1$, as shown below:
\begin{eqnarray*}
\mathcal{N}_{0,0}^{\left( 103,1\right) }\left( x,t\right)  &=&1, \\
\mathcal{N}_{0,1}^{\left( 103,1\right) }\left( x,t\right)  &=&100t-1, \\
\mathcal{N}_{1,1}^{\left( 103,1\right) }\left( x,t\right)  &=&2x \\
\mathcal{N}_{0,2}^{\left( 103,1\right) }\left( x,t\right) 
&=&9702t^{2}-198t+1, \\
\mathcal{N}_{1,2}^{\left( 103,1\right) }\left( x,t\right)  &=&198tx-2x, \\
\mathcal{N}_{2,2}^{\left( 103,1\right) }\left( x,t\right)  &=&4x^{2}-t \\
&&\vdots 
\end{eqnarray*}
These polynomials $\left\{ \mathcal{N}_{n,m}^{\left( 103,1\right) }\right\}
_{m=0}^{50}$ $0\leq n\leq m,$\ are finitely orthogonal with respect to the
weight function $\mathcal{W}_{103,1}\left( x,t\right) =\left( t-x^{2}\right)
^{\frac{1}{2}}t^{-103}e^{-1/t}$ on the paraboloid. Indeed,%
\begin{eqnarray*}
&&\mathfrak{e}_{103,1}^{N}\int\limits_{\mathbb{U}^{2}}\mathcal{N}%
_{n,m}^{\left( 103,1\right) }\left( x,t\right) ~\mathcal{N}_{n^{\prime
},m^{\prime }}^{\left( 103,1\right) }\left( x,t\right) \left( t-x^{2}\right)
^{\frac{1}{2}}t^{-103}e^{-1/t}\mathrm{d}x\mathrm{d}t \\
&=&\frac{a_{102}}{a_{102-n}}h_{m-n}^{\left( 102-n\right) }\delta
_{m,m^{\prime }}\delta _{n,n^{\prime }}.
\end{eqnarray*}

\subsubsection{Differential Relations}
The finite polynomials $\mathcal{N}_{\mathbf{k,}m}^{\left( p,\nu \right) }$ satisfy a
differential-difference equation in the next theorem.

\begin{theorem}
Define a differential operator%
\begin{equation*}
\mathcal{L}_{p,\nu }:=t^{2}\partial _{t}^{2}+\left( \mathcal{E}_{x}+\left(
\nu-p+\frac{d+3}{2}\right) \right) t\partial _{t}+\frac{1}{4} t {\Delta }_{x}+\frac{1-p}{2}\mathcal{E}_{x}
\end{equation*}%
for $(x,t)\in {\mathbb{U}}^{d+1}.$ For $m=0,1,2,\ldots ;$ $n=0,1,...,m,$ the polynomials $u=\mathcal{N}_{%
\mathbf{k,}m}^{\left( p,\nu \right) }$ satisfy the differential-difference
equation 
\begin{eqnarray*}
\mathcal{L}_{p,\nu }u &=&\left[ m\left( m-p+\nu +\frac{d+1}{2}\right)
-n\left( m+\nu +\frac{d-p}{2}\right) \right] u \\
&&-\left( m-n\right) \left( p-m-\nu -\frac{d+1}{2}\right) \mathcal{N}_{%
\mathbf{k,}m-1}^{\left( p-2,\nu \right) }.
\end{eqnarray*}
\end{theorem}

\begin{proof}
In view of the definition of $\mathcal{N}_{\mathbf{k,}m}^{\left( p,\nu \right)
}(x,t)$, it is enough to take $u=\mathcal{N}_{\mathbf{k,}%
m}^{\left( p,\nu \right) }(x,t)$ in (\ref{finite N}).  To simplify the presentation, we consider
\begin{equation*}
u(x,t)=f(t)\mathcal{H}\left( x,t\right) 
\end{equation*}%
where $f\left( t\right) =N_{m-n}^{\left( p-n-\gamma \right) }\left( t\right) 
$ and $\mathcal{H}\left( x,t\right) =t^{n/2}P_{\mathbf{k}}^{n}\left( \frac{x%
}{\sqrt{t}}\right) .$ We use the identities in Lemma \ref{Lemma1} for $%
\mathcal{H}\left( x,t\right) =t^{n/2}P_{\mathbf{k}}^{n}\left( \frac{x}{\sqrt{%
t}}\right) .$ The differential equation for the finite polynomial $%
N_{m}^{\left( p\right) }$ shows that $f$ satisfies the following equation%
\begin{eqnarray}
t^{2}f^{\prime \prime }+\left( \left( 2-p+n+\gamma \right) t+1\right)
f^{\prime } =\left( m-n\right) \left( m-p+\gamma +1\right)f. \label{equf}
\end{eqnarray}%
Differentiating $u$ yields
\begin{eqnarray}
&&t^{2}u_{tt}+t\mathcal{E}_{x}u_{t} =t^{2}f^{\prime \prime }\left( t\right) \mathcal{H}\left( x,t\right)
+tf^{\prime }\left( t\right) \left( 2t\partial _{t}+\mathcal{E}_{x}\right) 
\mathcal{H}\left( x,t\right)  \\ \notag
&&+tf\left( t\right) \left( t\partial _{t}^{2}+\mathcal{E}_{x}\partial
_{t}\right) \mathcal{H}\left( x,t\right) \label{A1}.
\end{eqnarray}%
Applying (\ref{L.2}) to the second term on the right hand side, it follows from (\ref{equf})
\begin{eqnarray*}
&&t^{2}u_{tt}+t\mathcal{E}_{x}u_{t}+\left( \left( 2-p+\gamma \right)
t+1\right) f^{\prime }\left( t\right) \mathcal{H}\left( x,t\right)  \\
&=&\left( m-n\right) \left( m-p+\gamma +1\right) v+tf\left( t\right) \left( t\partial _{t}^{2}+\mathcal{E}_{x}\partial
_{t}\right) \mathcal{H}\left( x,t\right).
\end{eqnarray*}%
By adding and subtracting the term $\left( \left( 2-p+\gamma \right)
t+1\right) f\left( t\right) \frac{\partial }{\partial {t}}\mathcal{H}\left(
x,t\right) $ in the last equation, we get%
\begin{eqnarray}
&&t^{2}u_{tt}+t\mathcal{E}_{x}u_{t}+\left( \left( 2-p+\gamma \right)
t+1\right) u_{t} \notag \\
&=&\left( m-n\right) \left( m-p+\gamma +1\right) u+\left( \left( 1-p\right)
t+1\right) f\left( t\right) \partial _{t}\mathcal{H}\left( x,t\right)  
\notag \\
&&+tf\left( t\right) \left[ t\partial _{t}^{2}+\left( \mathcal{E}_{x}+\gamma
+1\right) \partial _{t}\right] \mathcal{H}\left( x,t\right) .  \label{A2}
\end{eqnarray}%
Making use of (\ref{L.5}) in the second term on the right hand side of (\ref{A2}),
we obtain
\begin{eqnarray*}
&&t^{2}u_{tt}+t\mathcal{E}_{x}u_{t}+\left( \left( 2-p+\gamma \right)
t+1\right) u_{t} \\
&=&\left( m-n\right) \left( m-p+\gamma +1\right) u+\left( 1-p\right)
tf\left( t\right) \partial _{t}\mathcal{H}\left( x,t\right)  \\
&&+f\left( t\right) \partial _{t}\mathcal{H}\left( x,t\right) -\frac{1}{4}%
t\Delta _{x}u,
\end{eqnarray*}%
from which, using (\ref{L.2}) again in the second term on the right hand side
yields 
\begin{eqnarray*}
&&t^{2}u_{tt}+t\mathcal{E}_{x}u_{t}+\left( \left( 2-p+\gamma \right)
t+1\right) u_{t}+\frac{1}{4}t\Delta _{x}u+\frac{\left( 1-p\right) }{2}%
\mathcal{E}_{x}u \\
&=&\left( m-n\right) \left( m-p+\gamma +1\right) u+n\frac{\left( 1-p\right) 
}{2}u+f\left( t\right) \partial _{t}\mathcal{H}\left( x,t\right) 
\end{eqnarray*}%
where $\gamma=\nu+\frac{d-1}{2}$. Considering the identity $f\left( t\right) \partial _{t}\mathcal{H}\left(
x,t\right) =u_{t}-f^{\prime }\left( t\right) \mathcal{H}\left( x,t\right) $, we deduce that 
\begin{eqnarray*}
&&t^{2}u_{tt}+t\mathcal{E}_{x}u_{t}+\left( \nu-p +\frac{d+3}{2}\right) tu_{t}+%
\frac{1}{4}t\Delta _{x}u+\frac{\left( 1-p\right) }{2}\mathcal{E}_{x}u \\
&=&\left[ m\left( m-p+\nu +\frac{d+1}{2}\right) -n\left( m+\nu +\frac{d-p}{2}%
\right) \right] u-f^{\prime }\left( t\right) \mathcal{H}\left( x,t\right) .
\end{eqnarray*}%
Finally, using the recurrence relation (\ref{Nderrel}) for the function $f$ in the
second term of the right hand side, we conclude that 
\begin{eqnarray*}
&&t^{2}u_{tt}+t\mathcal{E}_{x}u_{t}+\left( \nu -p+\frac{d+3}{2}\right) tu_{t}+%
\frac{1}{4}t\Delta _{x}u+\frac{\left( 1-p\right) }{2}\mathcal{E}_{x}u \\
&=&\left[ m\left( m-p+\nu +\frac{d+1}{2}\right) -n\left( m+\nu +\frac{d-p}{2}%
\right) \right] u \\
&&-\left( m-n\right) \left( p-m-\nu -\frac{d+1}{2}\right) \mathcal{%
N}_{\mathbf{k,}m-1}^{\left( p-2,\nu \right) },
\end{eqnarray*}%
which completes the proof.
\end{proof}

\begin{theorem}
For the polynomials $\mathcal{N}_{\mathbf{k,}m}^{\left( p,\nu \right) }(x,t),
$ the following three-term recurrence relation holds for $%
m=0,1,...;n=0,1,...,m$%
\begin{eqnarray*}
&&\left( p-m-\nu -\frac{d+1}{2}\right) \left( p+n-2m-\nu -\frac{d-1}{2}%
\right) \mathcal{N}_{\mathbf{k,}m+1}^{\left( p,\nu \right) }\left(
x,t\right)  \\
&=&\left\{ \left( p+n-2m-\nu -\frac{d+1}{2}\right) \left( p+n-2m-\nu -\frac{%
d+3}{2}\right) \left( p+n-2m-\nu -\frac{d-1}{2}\right) t\right.  \\
&&\left. -\left( p-n-\nu -\frac{d-1}{2}\right) \left( p+n-2m-\nu -\frac{d+1}{%
2}\right) \right\} \mathcal{N}_{\mathbf{k,}m}^{\left( p,\nu \right) }\left(
x,t\right)  \\
&&-\left( m-n\right) \left( p+n-2m-\nu -\frac{d+3}{2}\right) \mathcal{N}_{%
\mathbf{k,}m-1}^{\left( p,\nu \right) }\left( x,t\right) 
\end{eqnarray*}
where $\mathcal{N}_{\mathbf{k},-1}^{(p,\nu)}(x,t)=0$ and $\mathcal{N}_{\mathbf{k},m-1}^{(p,\nu)}(x,t)=0$ for $|\mathbf{k}|=m$, so that the last term vanishes when $m=n$.
\end{theorem}

\begin{proof}
Replacing $m,p$ and $x$ in (\ref{Nrecrel}) by $m-n,~p-n-\gamma$ and $t$,
respectively, yields the corresponding relation 
\begin{eqnarray*}
&&\left( p-m-\gamma -1\right) \left( p+n-2m-\gamma \right) N_{m-n+1}^{\left(
p-n-\gamma \right) }\left( t\right)  \\
&=&\left\{ \left( p+n-2m-\gamma -1\right) \left( p+n-2m-\gamma -2\right)
\left( p+n-2m-\gamma \right) t\right.  \\
&&\left. -\left( p-n-\gamma \right) \left( p+n-2m-\gamma-1 \right) \right\}
N_{m-n}^{\left( p-n-\gamma \right) }\left( t\right)  \\
&&-\left( m-n\right) \left( p+n-2m-\gamma -2\right) N_{m-n-1}^{\left(
p-n-\gamma \right) }\left( t\right) 
\end{eqnarray*}%
where $\gamma =\nu +\frac{d-1}{2}.$ The desired relation follows upon multiplication by $t^{\frac{n}{2}%
}P_{\mathbf{k}}^{n}\left( \frac{x}{\sqrt{t}}\right) $.
\end{proof}

\begin{theorem}
 For $m=0,1,...;n=0,1,...,m$, the polynomials $\mathcal{N}_{\mathbf{k,}m}^{\left( p,\nu \right) }(x,t)$
satisfy the recurrence relation below
\begin{eqnarray}
&&\mathcal{N}_{\mathbf{k,}m+1}^{\left( p+2,\nu \right) }\left( x,t\right) \notag \\
&=&\left[ \left( p-n-\nu -\frac{d-1}{2}\right) t-1\right] \mathcal{N}_{%
\mathbf{k,}m}^{\left( p,\nu \right) }\left( x,t\right)   \notag \\
&&-\left( m-n\right) \left( p-m-\nu -\frac{d+1}{2}\right) t^{2}\mathcal{N}_{%
\mathbf{k,}m-1}^{\left( p-2,\nu \right) }\left( x,t\right)  \notag
\end{eqnarray}
where $\mathcal{N}_{\mathbf{k},-1}^{(p-2,\nu)}(x,t)=0$ and $\mathcal{N}_{\mathbf{k},m-1}^{(p-2,\nu)}(x,t)=0$ for $|\mathbf{k}|=m$, so that the last term vanishes when $m=n$.
\begin{proof}
Subtituting $m\rightarrow m-n,$ $p\rightarrow p-n-\nu -\frac{d}{2}+%
\frac{1}{2}$ and $x\rightarrow t$ in (\ref{Nrecrel2}) gives the next relation 
\begin{eqnarray*}
&&N_{m-n+1}^{\left( p-n-\nu -\frac{d-5}{2}\right) }\left( t\right)  \\
&=&\left[ \left( p-n-\nu -\frac{d-1}{2}\right) t-1\right] N_{m-n}^{\left(
p-n-\nu -\frac{d-1}{2}\right) }\left( t\right)  \\
&&-\left( m-n\right) \left( p-m-\nu -\frac{d+1}{2}\right)
t^{2}N_{m-n-1}^{\left( p-n-\nu -\frac{d+3}{2}\right) }\left( t\right) .
\end{eqnarray*}%
Finally, multiplying through by $t^{\frac{n}{2}}P_{\mathbf{k}}^{n}\left( \frac{x%
}{\sqrt{t}}\right) $  gives the required relation.
\end{proof}
\end{theorem}

\section{Finite orthogonal polynomials on the surface of a paraboloid}
In this section, we focus on finite orthogonal polynomial systems on the surface of the paraboloid
\begin{equation*}
\mathbb{U}_{0}^{d+1}:=\left\{ \left( x,t\right):\left\Vert x\right\Vert =\sqrt{t},\text{ }0< t<\infty \right\} .
\end{equation*}
In contrast to the solid paraboloid case, our approach relies on spherical harmonics on the surface of the paraboloid to establish orthogonality and derive the associated equations.
Suppose that $\varrho\left( t\right) $ be a nonnegative function on $\left(0,\infty
\right) $ satisfying $\int\limits_{0}^{\infty }t^{d-1}\varrho\left( t\right) 
\mathrm{d}t<\infty $. The inner product on the surface $\mathbb{U}_{0}^{d+1}$
is defined as
\begin{equation*}
\left\langle f,g\right\rangle _{\varrho}:=\mathfrak{e}_{\varrho}\int_{\mathbb{U}_{0}^{d+1}}f\left(
x,t\right) g\left( x,t\right) \varrho\left( t\right) \mathrm{d}\sigma \left(
x,t\right) 
\end{equation*}
where $\mathrm{d}\sigma $ represents the surface measure on $\mathbb{U}_{0}^{d+1}$ and $\mathfrak{e}_{\varrho}$ is a normalization factor ensuring that $\left\langle 1,1\right\rangle _{\varrho}=1.$ This bilinear form ${\langle }.,.{\rangle 
}_{\varrho}$ defines an inner product on the polynomial space $\mathbb{R}\left[ x,t%
\right] /\left\langle \left\Vert x\right\Vert ^{2}-t\right\rangle ,$ which
consists of polynomials in $x$ and $t$ modulo the ideal generated by $%
\left\Vert x\right\Vert ^{2}-t.$ Let ${\mathcal{U}}_{m}({\mathbb{U}}%
_{0}^{d+1},\varrho)$ denote the space of orthogonal polynomials with respect to ${%
\langle }.,.{\rangle }_{\varrho}.$\\
We now turn to two finite orthogonal polynomial families on the surface of the paraboloid. Their construction makes use of spherical harmonics, which provide a natural basis for describing the angular dependence of the polynomials. For each family, we establish the relevant orthogonality properties and derive the associated differential equations. We first consider the following family.

\subsection{First finite class on the surface of the paraboloid}
On the surface $\mathbb{U}_{0}^{d+1}$, we consider the weight function $\varrho_{p,q}=\frac{t^{q}}{\left( 1+t\right)
^{p+q}}$ and the associated inner product 
\begin{equation*}
\left\langle f,g\right\rangle _{p,q}=\mathfrak{e}_{p,q}\int\limits_{\mathbb{U}%
_{0}^{d+1}}f\left( x,t\right) g\left( x,t\right) t^{q}\left( 1+t\right)
^{-\left( p+q\right) }\mathrm{d}\sigma \left( x,t\right) ,
\end{equation*}%
where the normalization constant is $\mathfrak{e}_{p,q}=\frac{1}{\varpi _{d}}a_{p-\frac{d-1}{2},q+\frac{d-1}{2}}$, with $\varpi _{d}$ denoting
the surface area of the unit sphere $\mathbb{S}^{d-1}$ and $a_{p,q}$ is
given as in (\ref{Def:normcons M}). Indeed, under the substitution $x=\sqrt{t}\eta,$ the integral on the surface of the
paraboloid takes the following form

\begin{eqnarray*}
\int_{\mathbb{U}_{0}^{d+1}}f\left( x,t\right) \mathrm{d}\sigma \left(
x,t\right) &=&\int \limits_{0}^{\infty }\int_{\left \Vert x\right \Vert
=\sqrt{t}}f\left( x,t\right) \mathrm{d}\sigma \left( x,t\right) \\
&=&\int \limits_{0}^{\infty }t^{\frac{d-1}{2}}\int_{\mathbb{S}^{d-1}}f\left( \sqrt{t}\eta ,t\right) \mathrm{d}\sigma \left( \eta \right) \mathrm{d}t,
\end{eqnarray*}%
from which, it follows
\begin{eqnarray*}
\left \langle 1,1\right \rangle _{p,q}=\mathfrak{e}_{p,q}\int \limits_{0}^{\infty }\frac{t^{q+\frac{d-1}{2}}}{t^{p+q}} \mathrm{d}t\int_{\mathbb{S}^{d-1}} \mathrm{d}\sigma \left( \eta \right).
\end{eqnarray*}
Here, the first integral is finite provided that
$$
p>\frac{d+1}{2}, q>-\frac{d+1}{2}
$$
and the normalization constant is given by $\mathfrak{e}_{p,q}=\frac{1}{\varpi _{d}}a_{p-\frac{d-1}{2},q+\frac{d-1}{2}}$ such that $\left \langle 1,1\right \rangle _{p,q}=1$ where $\varpi _{d}$ denotes the surface area of $\mathbb{S}^{d-1}$ defined by $\varpi _{d}=\frac{2\pi ^{d/2}}{\Gamma \left( d/2\right) }$ and $a_{p,q}$ is defined as in (\ref{Def:normcons M}). 

\subsubsection{First finite orthogonal structure on the surface of the paraboloid}

We establish a basis of $\mathcal{U}_{m}\left( \mathbb{U}_{0}^{d+1},\varrho_{p,q}\right) $ using the first finite orthogonal polynomials $M_{m}^{\left( p,q\right) }$ and spherical harmonics as follows:

\begin{proposition}
For $n=0,1,\ldots $ let $\left\{ Y_{l}^{n}:1\leq l\leq \dim \mathcal{H}%
_{n}^{d}\right\} $ denote an orthonormal basis of $\mathcal{H}_{n}^{d}$. For 
$0\leq n\leq m,$ $1\leq l\leq \dim \mathcal{H}_{n}^{d},$ define 
\begin{equation}
\mathcal{T}_{m,n,l}^{p,q,M}\left( x,t\right) =M_{m-n}^{\left( p-n-\frac{d-1}{2},q+n+\frac{d-1}{2}\right) }\left( t\right) t^{\frac{n}{2}%
}Y_{l}^{n}\left( \frac{x}{\sqrt{t}}\right).
\label{Mpoly onsurface}
\end{equation}
For fixed parameters $p>0$ and $d$, define
$$
I_{\max}^{(3)}
=
\max\left\{
m\in\mathbb{N}_0:
2m+\frac{d+1}{2}<p
\right\}.
$$
Then, for $q>-\frac{d+1}{2}$,  the family $\left\{ \mathcal{T}_{m,n,l}^{p,q,M}:0\leq n\leq m,\text{ }1\leq l\leq
\dim \mathcal{H}_{n}^{d}\right\} $ provides an orthogonal basis of $\mathcal{U}%
_{m}\left( \mathbb{U}_{0}^{d+1},\varrho_{p,q}\right) $within the finite range $0 \leq m,m^{\prime }\leq  I_{\max}^{(3)}$. In particular,
\begin{equation}
\left\langle \mathcal{T}_{m,n,l}^{p,q,M},\mathcal{T}_{m^{\prime },n^{\prime },l^{\prime
}}^{p,q,M}\right\rangle _{p,q}=\mathcal{H}_{m,n}^{p,q}\delta _{m,m^{\prime }}\delta _{n,n^{\prime }}\delta
_{l,l^{\prime }},  \label{Mpoly_orthogonal}
\end{equation}%
where 
\begin{equation}
\mathcal{H}_{m,n}^{p,q}=\left\langle\mathcal{ T}_{m,n,l}^{p,q,M},\mathcal{T}_{m,n,l}^{p,q,M}\right\rangle
_{p,q}=\frac{a_{p-\frac{d-1}{2},q+\frac{d-1}{2}}}{a_{p-n-
\frac{d-1}{2},q+n+\frac{d-1}{2}}}h_{m-n}^{(p-n-\frac{d-1}{2
},q+n+\frac{d-1}{2})}  \label{Mpoly_orthonormal}
\end{equation}%
where $h_{m}^{\left( p,q\right) }$ is the norm square of the
polynomials $M_{m}^{\left( p,q\right) }$ defined in (\ref{Def:norm M}).
\end{proposition}

\begin{proof}
The definition of $\mathcal{T}_{m,n,l}^{p,q,M}$ allows us to express
\begin{eqnarray*}
\left\langle \mathcal{T}_{m,n,l}^{p,q,M},\mathcal{T}_{m^{\prime },n^{\prime },l^{\prime
}}^{p,q,M}\right\rangle &=&\mathfrak{e}_{p,q}\int_{\mathbb{U}%
_{0}^{d+1}}\mathcal{T}_{m,n,l}^{p,q,M}\left( x,t\right) \mathcal{T}_{m^{\prime },n^{\prime
},l^{\prime }}^{\text{ }p,q,M}\left( x,t\right) t^{q}\left( 1+t\right)
^{-\left( p+q\right) }\mathrm{d}\sigma \left( x,t\right) \\
&=&\frac{1}{\varpi _{d}}a_{p-\frac{d-1}{2},q+\frac{d-1}{2}}\int\limits_{0}^{\infty }\int_{\left\Vert x\right\Vert =\sqrt{t}%
}M_{m-n}^{\left( p-n-\frac{d-1}{2},q+n+\frac{d-1}{2}
\right) }\left( t\right) M_{m^{\prime }-n^{\prime }}^{\left( p-n^{\prime }-%
\frac{d-1}{2},q+n^{\prime }+\frac{d-1}{2}\right) }\left(
t\right) \\
&&\times Y_{l}^{n}\left( \frac{x}{\sqrt{t}}\right) Y_{l^{\prime
}}^{n^{\prime }}\left( \frac{x}{\sqrt{t}}\right) t^{\frac{
n+n^{\prime }}{2}}t^{q}\left( 1+t\right) ^{-\left( p+q\right) }\mathrm{d}%
\sigma \left( x,t\right) .
\end{eqnarray*}

Applying the substitution $\frac{x}{\sqrt{t}}=\eta ,$ we obtain
\begin{eqnarray*}
&=&a_{p-\frac{d-1}{2},q+\frac{d-1}{2}}\int\limits_{0}^{%
\infty }M_{m-n}^{\left( p-n-\frac{d-1}{2},q+n+\frac{d-1}{2}\right) }\left( t\right) M_{m^{\prime }-n^{\prime }}^{\left( p-n^{\prime }-%
\frac{d-1}{2},q+n^{\prime }+\frac{d-1}{2}\right) }\left(
t\right) t^{\frac{m+m^{\prime }+d-1}{2}
+q}\left( 1+t\right) ^{-\left( p+q\right) }dt \\
&&\times \frac{1}{\varpi _{d}}\int_{\mathbb{S}^{d-1}}Y_{l}^{n}\left( \eta
\right) Y_{l^{\prime }}^{n^{\prime }}\left( \eta \right) \mathrm{d}\sigma
\left( \eta \right) .
\end{eqnarray*}

Using the fact that $Y_{l}^{n}$ is an orthonormal basis, we can write
\begin{eqnarray*}
\left\langle \mathcal{T}_{m,n,l}^{p,q,M},\mathcal{T}_{m^{\prime },n^{\prime },l^{\prime }}^{%
\text{ }p,q,M}\right\rangle &=&\delta _{n,n^{\prime }}\delta _{l,l^{\prime
}}~a_{p-\frac{d-1}{2},q+\frac{d-1}{2}}\int\limits_{0}^{%
\infty }M_{m-n}^{\left( p-n-\frac{d-1}{2},q+n+\frac{d-1}{2}\right) }\left( t\right) M_{m^{\prime }-n}^{\left( p-n-%
\frac{d-1}{2},q+n+\frac{d-1}{2}\right) }\left(
t\right) \\
&&\times \frac{t^{q+n+\frac{d-1}{2}}}{\left( 1+t\right) ^{p+q}}dt
\\
&=&\frac{a_{p-\frac{d-1}{2},q+\frac{d-1}{2}}}{a_{p-n-%
\frac{d-1}{2},q+n+\frac{d-1}{2}}}h_{m-n}^{(p-n-\frac{d-1}{2%
},q+n+\frac{d-1}{2})}\delta _{m,m^{\prime }}\delta
_{n,n^{\prime }}\delta _{l,l^{\prime }}.
\end{eqnarray*}
Since $Y_l^n(x)$ is homogeneous of degree $n$ and the finite polynomial $M_{m-n}$ has degree $m-n$, each polynomial in the family of the polynomials $\mathcal{T}_{m,n,l}^{p,q,M}$ is a polynomial of total degree $m$ and they are linear independent. Furthermore, (see \cite{X6})
\[
\sum_{n=0}^m \dim\mathcal{H}_n^d
=
\binom{m+d-1}{m}
+
\binom{m+d-2}{m-1}
=
\dim\mathcal{U}_{m}\left( \mathbb{U}_{0}^{d+1},\varrho_{p,q}\right).
\]
Thus, the family is an orthogonal basis of $\mathcal{U}_{m}\left( \mathbb{U}_{0}^{d+1},\varrho_{p,q}\right).$
\end{proof}

\subsubsection{Differential Equation}

Following the approach for the solid paraboloid, the first class  of finite orthogonal polynomials $\mathcal{T}_{m,n,l}^{p,q,M}\left( x,t\right) $ on the surface of the paraboloid are solutions of a second order differential
equation for $q=-\frac{1}{2}.$

\begin{theorem}
\label{equ-first}For $d\geq 2\ $and $q=-\frac{1}{2}$, define the operator 
\begin{equation*}
\mathcal{L}_{p}:=t\left( 1+t\right) \partial t^{2}+\left( \left( \frac{d+3}{2}-p\right) t+\frac{d}{2}\right) \partial t+\frac{1+t}{4t}\Delta
_{0}^{\left( \eta \right)}, \quad  (x,t)\in {\mathbb{U}_0}^{d+1}
\end{equation*}
where $\Delta _{0}^{\left( \eta \right) }$ denotes the Laplace-Beltrami
operator in $\eta =\frac{x}{\sqrt{t}}\in \mathbb{S}^{d-1}.$
Then, the polynomial $u=\mathcal{T}_{m,n,l}^{p,-\frac{1}{2},M}\left( x,t\right) $ satisfies
the differential equation 
\begin{equation}
\mathcal{L}_{p}u=\left[m(m-p+\frac{d+1}{2})-\frac{n}{2}\left( 2m+d-p-\frac{1}{2}\right)  \right] u.
\label{difeqMpoly_onsurface}
\end{equation}%

\begin{proof}
 For $\eta =\frac{x}{\sqrt{t}},$
let's write it as follows
\begin{equation*}
u(x,t)=\mathcal{T}_{m,n,l}^{p,q,M}\left( x,t\right) =h\left( t\right) t^{\frac{n}{2}%
}Y_{l}^{n}\left( \eta \right)
\end{equation*}%
where $h\left( t\right) =M_{m-n}^{\left( p-n-\frac{d-1}{2},q+n+%
\frac{d-1}{2}\right) }\left( t\right) .$ From the differential
equation (\ref{equ-M}) of the polynomials $M_{m}^{\left(
p,q\right) }\left( x\right) $, we obtain the following differential equation for the polynomial $f\left(
t\right) =h\left( t\right) t^{\frac{n}{2}}$
\begin{eqnarray*}
&&t\left( 1+t\right) f^{\prime \prime }\left( t\right) +\left( \left( \tfrac{d+3%
}{2}-p\right) t+q+\tfrac{d+1}{2}\right) f^{\prime }\left( t\right)-
\frac{1+t}{4t} n\left( n+2q+d-1\right) f \left( t\right) \\
&=&\left\{m(m-p+\frac{d+1}{2})-\frac{n}{2}\left( 2m+d+q-p\right) \right\} f\left( t\right)
\end{eqnarray*}%
Since for $q=-\frac{1}{2}$, the term $-n(n+d-2)$ coincides with the eigenvalue of the Laplace-Beltrami operator $\Delta_0^{(\eta)}$. Thus, multiplying the preceding identity by $Y_{l}^{n}\left( \eta \right)$ and using the relation $-n(n+d-2)Y_{l}^{n}\left( \eta \right)=\Delta_0^{(\eta)}Y_{l}^{n}\left( \eta \right)$, we arrive at
\begin{align*}
\left[ t\left( 1+t\right) \partial t^{2}+\left( \left( \tfrac{d+3}{2}-p\right) t+\frac{d}{2}\right) \partial t+\frac{1+t}{4t}\Delta
_{0}^{\left( \eta \right) }\right] u\\
=\left[m(m-p+\frac{d+1}{2})-\frac{n}{2}\left( 2m+d-p-\frac{1}{2}\right)  \right] u
\end{align*}
Thus, the proof is completed.
\end{proof}
\end{theorem}

\subsubsection{Limit Relation}

Following the same approach as in Theorem \ref{limit-theorem}, we will obtain a limit relationship between the
finite polynomials $\mathcal{T}_{m,n,l}^{p,q,M}\left( x,t\right) $ on the surface of
the paraboloid and Laguerre polynomials $\mathcal{T}_{m,n,l}^{q,L}\left( x,t\right) $
on the surface of the paraboloid in view of the relation (\ref{limit}).

Under the scaling $t\rightarrow t/p$, the weight function
\[
\varrho_{p,q}\left(\frac{t}{p}\right)
=p^{-q}t^q\left(1+\frac{t}{p}\right)^{-(p+q)},
\]
from which it follows
\[
\lim_{p\to\infty}p^q
\varrho_{p,q}\left(\frac{t}{p}\right)
=t^qe^{-t}
=:\varrho_q^L(t),
\]
which is the Laguerre weight on the surface of the paraboloid. Furthermore, the normalization constant is
\[
\mathfrak{e}_{p,q}=\frac{1}{\varpi_d}
\frac{\Gamma(p+q)}
{\Gamma(p-\frac{d+1}{2})\Gamma(q+\frac{d+1}{2})},
\]
where $\varpi_d$ is the surface area of the unit sphere $\mathbb{S}^{d-1}$. In view of the gamma-ratio asymptotic formula (\ref{asym}), we obtain
\[
\lim_{p\to\infty}\frac{\mathfrak{e}_{p,q}}{p^{q+\frac{d+1}{2}}}
=\frac{1}{\varpi_d\Gamma(q+\frac{d+1}{2})},
\]
which gives the normalization constant for the Laguerre polynomials on the surface as $p\to\infty$, with $q$ and $d$ fixed.
\begin{theorem}
The limiting relation connecting $\mathcal{T}_{m,n,l}^{p,q,M}\left( x,t\right) $  and $\mathcal{T}_{m,n,l}^{q,L}\left( x,t\right) $ is given by%
\begin{align*}
\underset{p\rightarrow \infty }{\lim }p^{n/2}\mathcal{T}_{m,n,l}^{p,q,M}\left( \frac{x}{\sqrt{p}},\frac{t}{p}\right) =\left( -1\right) ^{m-n}\left( m-n\right) !L_{m-n}^{q+n+\frac{d-1}{2}}\left( t\right) t^{\frac{n}{2}}Y_{l}^{n}\left( \frac{x}{\sqrt{t}}%
\right) \\
=\left( -1\right) ^{m-n}\left( m-n\right) !\mathcal{T}_{m,n,l}^{q,L}\left(
x,t\right) .
\end{align*}
\end{theorem}

\begin{remark}
The following limit relation holds between the norm square of the polynomial $\mathcal{T}_{m,n,l}^{p,q,M} $ in Proposition 4.1 and the norm square of Laguerre polynomials $\mathcal{T}_{m,n,l}^{q,L}$ on the surface given by (\ref{norm-sur})
$$
\lim_{p\to\infty}p^{n}\mathcal{H}_{m,n}^{(p,q,M)}
=(m-n)!(q+\frac{d+1}{2})_m
=(m-n)!^2 \left\|\mathcal{T}_{m,n,l}^{q,L}\right\|^{2}. 
$$
This agrees with the factor $(-1)^{m-n}(m-n)!$ in the limiting relation for the polynomials and establishes the corresponding limit of their orthogonality constants.
\end{remark}

\begin{remark}
If we write $t\rightarrow \frac{t}{p}$ and $x\rightarrow \frac{x}{\sqrt{p}}$ in Theorem \ref{equ-first} and then
take the limit as $p\rightarrow \infty ,$ we find that
\begin{equation*}
\left( t\partial _{t}^{2}+\left( \frac{d}{2}-t\right) \partial _{t}+\frac{1}{%
4t}\Delta _{0}^{\left( \eta\right) }\right) \mathcal{T}_{m,n,l}^{-\frac{1}{2},L}\left(
x,t\right) =\left( -m+\frac{n}{2}\right) \mathcal{T}_{m,n,l}^{-\frac{1}{2},L}\left(
x,t\right) ,
\end{equation*}%
which is the differential equation for the Laguerre polynomials $\mathcal{T}_{m,n,l}^{-%
\frac{1}{2},L}\left( x,t\right) $ on the surface of the paraboloid for $q=-%
\frac{1}{2}.$
\end{remark}

\subsection{Second finite class on the surface of the paraboloid}
Consider the weight function $\varrho_{p}\left( t\right) =t^{-p}e^{-\frac{1}{t}}$, 
$p>\frac{d+1}{2},$ then the inner product becomes 
\begin{equation*}
\left\langle f,g\right\rangle _{p}=\mathfrak{e}_{p}\int_{\mathbb{U}_{0}^{d+1}}f\left(
x,t\right) g\left( x,t\right) t^{-p}e^{-\frac{1}{t}}\mathrm{d}\sigma \left(
x,t\right) 
\end{equation*}%
on the surface $\mathbb{U}_{0}^{d+1}$ where $\mathfrak{e}_{p}=\frac{1}{\varpi _{d}}\frac{1}{\int\limits_{0}^{\infty }t^{\frac{d-1}{2}-p}e^{-%
\frac{1}{t}}\mathrm{d}t}=\frac{1}{\varpi _{d}}\frac{1}{\Gamma \left( p-\frac{%
d+1}{2}\right) }$ such that $\left\langle 1,1\right\rangle _{p}=1$ where $\varpi _{d}$ is the
surface area of $\mathbb{S}^{d-1}.$

\subsubsection{Second finite orthogonal structure on the surface of the paraboloid}

Similar to the first class, it is possible to give a basis of the $\mathcal{U}%
_{m}\left( \mathbb{U}_{0}^{d+1},\varrho_{p}\right) $ in terms of the finite
orthogonal polynomials $N_{m}^{\left( p\right) }$ and spherical harmonics in
the next proposition.

\begin{proposition}
For $n=0,1,\ldots $ let $\left\{ Y_{l}^{n}:1\leq l\leq \dim \mathcal{H}%
_{n}^{d}\right\} $ denote an orthonormal basis of $\mathcal{H}_{n}^{d}$. For 
$0\leq n\leq m,$ $1\leq l\leq \dim \mathcal{H}_{n}^{d},$ define 
\begin{equation}
\mathcal{T}_{m,n,l}^{p,N}\left( x,t\right) =N_{m-n}^{\left( p-n-\frac{d-1}{2}
\right) }\left( t\right) t^{\frac{n}{2}}Y_{l}^{n}\left( \frac{x}{\sqrt{t}}%
\right). \label{Defsur1}
\end{equation}
For fixed parameters $p>0$ and $d$, define
$$
I_{\max}^{(4)}
=
\max\left\{
m\in\mathbb{N}_0:
2m+\frac{d+1}{2}<p
\right\}.
$$
Then the family $\left\{ \mathcal{T}_{m,n,l}^{p,N}:0\leq n\leq m,\text{ }1\leq l\leq
\dim \mathcal{H}_{n}^{d}\right\} $ form an orthogonal basis of $\mathcal{U}%
_{m}\left( \mathbb{U}_{0}^{d+1},\varrho_{p}\right)$ for all integers satisfying $0 \leq m,m^{\prime }\leq  I_{\max}^{(4)}$.  Indeed, we have 
\begin{equation*}
\left\langle \mathcal{T}_{m,n,l}^{p,N},\mathcal{T}_{m^{\prime },n^{\prime },l^{\prime }}^{\text{ 
}p,N}\right\rangle _{p}=\frac{\left( m-n\right) !\Gamma \left( p-m-\frac{d-1}{2%
}\right) }{\Gamma \left( p-\frac{d+1}{2}\right)
\left( p+n-2m-\frac{d+1}{2}\right) }\delta _{m,m^{\prime }}\delta
_{n,n^{\prime }}\delta _{l,l^{\prime }}.
\end{equation*}
\end{proposition}

\subsubsection{Differential Relation}

Following the same approach as for the solid paraboloid, we obtain the following theorem for this family of finite orthogonal polynomials on the paraboloid surface.

\begin{theorem}
Let $d\geq 2.$ Define the operator
\begin{eqnarray*}
\mathcal{R}_p:=t^{2}\partial_t ^{2} +\left( \frac{d+3}{2}
-p\right) t\partial_t+\frac{1}{4}\Delta _{0}^{\left( \eta \right) }
\end{eqnarray*}
for $(x,t)\in {\mathbb{U}_0}^{d+1}.$ The polynomials $\mathcal{T}_{m,n,l}^{p,N}(x,t)$ satisfy the next differential-difference equation
\begin{eqnarray*}
\mathcal{R}_p \mathcal{T}_{m,n,l}^{p,N} &=&\left[ m\left( m-p+\frac{d+1}{2}\right) -\frac{n}{2}\left( 2m-p+d-\frac{1}{2}\right) \right] \mathcal{T}_{m,n,l}^{p,N} \\
&&-\left( m-n\right) \left( p-m-\frac{d+1}{2}\right) \mathcal{T}_{m-1,n,l}^{p-2,N}
\end{eqnarray*}%
where $\frac{x}{\sqrt{t}}=\eta \in \mathbb{S}^{d-1}$.
\end{theorem}

\begin{proof}
By applying the substitution $\frac{x}{\sqrt{t}}=\eta$, the
polynomial $\mathcal{T}_{m,n,l}^{p,N} $ can be written as $
\mathcal{T}_{m,n,l}^{p,N} =h\left( t\right) t^{\frac{n}{2}}Y_{l}^{n}\left( \eta \right) $ where $
h\left( t\right) =N_{m-n}^{\left( p-n-\frac{d-1}{2}\right) }\left(
t\right) .$ From the differential equation (\ref{Dif-N}), the polynomial $%
h\left( t\right) $ satisfies%
\begin{equation*}
t^{2}h^{\prime \prime }\left( t\right) +\left( \left( 2-p+n+\frac{d-1}{2}\right) t+1\right) h^{\prime }\left( t\right) -\left( m-n\right)
\left( m-p+\frac{d+1}{2}\right) h\left( t\right) =0.
\end{equation*}
If we use the recurrence relation (\ref{Nderrel}) for univariate finite
polynomial $N_{m}^{\left( p\right) }\left( t\right) ,$ we can write the next result
\begin{eqnarray*}
&&t^{2}h^{\prime \prime }\left( t\right) +\left( \frac{d+3}{2}-p+n
\right) th^{\prime }\left( t\right) +\left( m-n\right) \left( p-m-\frac{d+1}{2}\right)
N_{m-n-1}^{\left( p-n-\frac{d+3}{2}\right) }\left( t\right) \\
&=&\left( m-n\right)
\left( m-p+\frac{d+1}{2}\right) h\left( t\right) ,
\end{eqnarray*}%
from which the polynomial $f\left( t\right) =h\left( t\right) t^{\frac{n}{2}%
} $ satisfies 
\begin{eqnarray*}
&&t^{2}f^{\prime \prime }\left( t\right) +\left( \frac{d+3}{2}-p
\right) tf^{\prime }\left( t\right) -\frac{1}{4}n\left( n+d-2\right)
f\left( t\right) \\
&&+(m-n)(p-m-\frac{d+1}{2})N_{m-n-1}^{\left( p-n-\frac{d+3}{2}\right) }\left( t\right) t^{\frac{n}{2}} \\
&=&\left[ m\left( m-p+\frac{d+1}{2}\right) -n\left( m-\frac{p}{2}+%
\frac{d}{2}-\frac{1}{4}\right) \right] f\left( t\right).
\end{eqnarray*}

The obtained equation is also valid for $\mathcal{T}_{m,n,l}^{p,N}(x,t)
=f\left( t\right) Y_{l}^{n}\left( \eta \right) $ 
\begin{eqnarray*}
&&t^{2}\partial_{t}^{2}\mathcal{T}_{m,n,l}^{p,N} +\left( \frac{d+3}{2}
-p\right) t\partial_{t} \mathcal{T}_{m,n,l}^{p,N} +\frac{1}{4%
}\Delta _{0}^{\left( \eta \right) }\mathcal{T}_{m,n,l}^{p,N} \\
&=&\left[ m\left( m-p+\frac{d+1}{2}\right) -n\left( m-\frac{p}{2}+%
\frac{d}{2}-\frac{1}{4}\right) \right] \mathcal{T}_{m,n,l}^{p,N}  \\
&&-\left( m-n\right) \left( p-m-\frac{d+1}{2}\right) \left[
N_{m-n-1}^{\left( p-n-\frac{d+3}{2}\right) }\left( t\right) t^{\frac{n}{2}%
}Y_{l}^{n}\left( \eta \right) \right] .
\end{eqnarray*}%
In view of definition of $\mathcal{T}_{m,n,l}^{p,N} \left( x,t\right) ,$ we arrive at
\begin{eqnarray*}
&&t^{2}\partial_{t}^{2}\mathcal{T}_{m,n,l}^{p,N} +\left( \frac{d+3}{2}
-p\right) t\partial_{t} \mathcal{T}_{m,n,l}^{p,N} +\frac{1}{4%
}\Delta _{0}^{\left( \eta \right) }\mathcal{T}_{m,n,l}^{p,N} \\
&=&\left[ m\left( m-p+\frac{d+1}{2}\right) -n\left( m-\frac{p}{2}+%
\frac{d}{2}-\frac{1}{4}\right) \right] \mathcal{T}_{m,n,l}^{p,N}  \\
&&-\left( m-n\right) \left( p-m-\frac{d+1}{2}\right) \mathcal{T}_{m-1,n,l}^{p-2,N},
\end{eqnarray*}%
which is the desired equation.
\end{proof}

\end{document}